\documentclass[12pt,a4paper]{amsart}
\usepackage[margin=3.5cm]{geometry}
\usepackage[T1]{fontenc}
\usepackage{lmodern}
\usepackage[english]{babel}
\usepackage{amsmath,amssymb,amsthm,mathtools,esint}
\usepackage{bm,blkarray,mathrsfs}
\providecommand{\llbracket}{\mathopen{[\![}}
\providecommand{\rrbracket}{\mathclose{]\!]}}
\mathtoolsset{showonlyrefs}
\numberwithin{equation}{section}

\usepackage[dvipsnames]{xcolor}
\usepackage{graphicx,subcaption,tikz-cd}
\usetikzlibrary{angles,arrows.meta,calc,decorations.markings,fit,intersections,positioning,quotes,shapes.misc}
\colorlet{referenceface}{black!12}
\colorlet{domainfill}{gray!20}
\colorlet{contextedge}{black!55}

\tikzset{>={Latex},every picture/.append style={line width=.75pt}}
\tikzcdset{arrow style=tikz,diagrams={>={Stealth[round,length=4pt,width=4.95pt,inset=2.75pt]}}}

\usepackage{enumerate,verbatim}
\IfFileExists{ulem.sty}{\usepackage[normalem]{ulem}}{}
\usepackage{aliascnt,hyperref,cleveref}

\theoremstyle{plain}

\newtheorem{theorem}{Theorem}[section]

\newaliascnt{lemma}{theorem}
\newtheorem{lemma}[lemma]{Lemma}
\aliascntresetthe{lemma}

\newaliascnt{proposition}{theorem}
\newtheorem{proposition}[proposition]{Proposition}
\aliascntresetthe{proposition}

\newaliascnt{corollary}{theorem}
\newtheorem{corollary}[corollary]{Corollary}
\aliascntresetthe{corollary}

\newaliascnt{conjecture}{theorem}

\aliascntresetthe{conjecture}

\newaliascnt{assumption}{theorem}
\newtheorem{assumption}[assumption]{Assumption}
\aliascntresetthe{assumption}

\theoremstyle{definition}

\newaliascnt{definition}{theorem}
\newtheorem{definition}[definition]{Definition}
\aliascntresetthe{definition}

\newaliascnt{problem}{theorem}

\aliascntresetthe{problem}

\newaliascnt{example}{theorem}

\aliascntresetthe{example}

\newaliascnt{remark}{theorem}
\newtheorem{remark}[remark]{Remark}
\aliascntresetthe{remark}

\crefname{theorem}{Theorem}{Theorems}
\crefname{lemma}{Lemma}{Lemmas}
\crefname{proposition}{Proposition}{Propositions}
\crefname{corollary}{Corollary}{Corollaries}
\crefname{conjecture}{Conjecture}{Conjectures}
\crefname{assumption}{Assumption}{Assumptions}
\crefname{definition}{Definition}{Definitions}
\crefname{problem}{Problem}{Problems}
\crefname{example}{Example}{Examples}
\crefname{remark}{Remark}{Remarks}
\crefname{section}{Section}{Sections}
\crefname{figure}{Figure}{Figures}
\Crefname{figure}{Figure}{Figures}

\newcommand{\ZZ}{\mathbb{Z}}
\newcommand{\RR}{\mathbb{R}}
\newcommand{\CC}{\mathbb{C}}

\newcommand{\PP}{\mathbb{P}}

\newcommand{\imunit}{\mathrm{i}}

\def\torus{\mathbb T}

\def\graph{\mathsf{G}}
\def\Rpos{\RR_{>0}}

\def\bl{\mathsf b}
\def\wh{\mathsf w}
\def\f{\mathsf f}
\def\e{\mathsf e}
\def\vert{{\mathsf{u}}}

\def\zz{\bm \alpha}

\def\dabel{\bm{S}}
\def\AZ{\mathrm{AZ}}

\def\wt{\mathrm{wt}}

\def\kast{\mathsf{K}}

\def\side{e} 

\def\kast{\mathsf{K}}
\def\charpoly{\mathsf{P}}

\def\curve{\Sigma} 

\def\node{n}
\def\algebraictorus{(\CC^\times)^2}

\def\ts{{\mathcal{X}_N}}

\DeclareMathOperator{\im}{im}

\DeclareMathOperator{\res}{res}

\DeclareMathOperator{\sign}{sign}

\DeclareMathOperator{\convHull}{Convex-hull}

\tikzset{
    nvert/.style={
        draw,
        circle,
        fill=black,
        minimum size=3pt,
        inner sep=0pt
    },
    redvert/.style={
        draw=Orange,
        circle,
        fill=Orange,
        minimum size=3pt,
        inner sep=0pt
    },
    greenvert/.style={
        draw=black,
        circle,
        fill=black,
        minimum size=3pt,
        inner sep=0pt
    },
    Greenvert/.style={
        draw=Green,
        circle,
        fill=Green,
        minimum size=3pt,
        inner sep=0pt
    },
    bluevert/.style={
        draw=black,
        circle,
        fill=black,
        minimum size=3pt,
        inner sep=0pt
    },
    bvert/.style={
        draw,
        circle,
        fill=black,
        minimum size=5pt,
        inner sep=0pt
    },
    wvert/.style={
        draw,
        circle,
        fill=white,
        minimum size=5pt,
        inner sep=0pt
    }
}

\newcommand\restr[2]{{%
    \left.\kern-\nulldelimiterspace
    #1
    \vphantom{\big|}
    \right|_{#2}
}}

\title{Tau functions in the dimer model}

\author{Tomas Berggren}
\address{Department of Mathematics \& Statistics, University of South Florida, USA}
\email{tberggren@usf.edu}

\author{Alexei Borodin}
\address{Department of Mathematics, Massachusetts Institute of Technology, USA}
\email{borodin@math.mit.edu}

\author{Terrence George}
\address{Tata Institute of Fundamental Research-Centre for Applicable Mathematics}
\email{terrence@tifrbng.res.in}

\date{}

\tikzset{
  azgray/.style={draw=contextedge,line width=.65pt},
  azactive/.style={draw=black,line width=1pt},
  azgrayb/.style={
    draw=black!60,
    circle,
    fill=black!50,
    minimum size=5pt,
    inner sep=0pt
  },
  azgrayw/.style={
    draw=black!60,
    circle,
    fill=white,
    minimum size=5pt,
    inner sep=0pt
  },
  azweight/.style={
    font=\scriptsize,
    inner sep=.75pt,
    fill=white,
    fill opacity=1,
    text opacity=1
  },
  azinline/.style={baseline=(current bounding box.center)}
}
\newif\ifshowsuggestions
\showsuggestionstrue

\begin{document}

\begin{abstract}
For a periodic bipartite planar dimer model, the toric Kasteleyn matrix and a choice of boundary conditions determine a line bundle on
the spectral curve. We define the associated $\tau$-function as the canonical element of its determinant of cohomology. We identify
this $\tau$-function with the multiweb partition function on a corresponding finite subgraph and with a theta function on the Jacobian
of the spectral curve. Its bilinear identity generalizes Kuo's graphical condensation in the first representation and is Fay's trisecant identity in the second. The multiweb formula gives a combinatorial interpretation for the cluster variables obtained by applying spider moves in general periodic bipartite graphs, extending Speyer's perfect matching formula for the octahedron recurrence.
\end{abstract}

\maketitle

\section{Introduction}

Two seemingly different classes of bilinear identities arise in the study of dimer models: graphical condensation identities for partition functions of finite graphs and Fay's identities for theta functions on the Jacobian of the spectral curve of a periodic graph. Both are reminiscent of the bilinear identities satisfied by $\tau$-functions in the theory of integrable systems. In this paper, we give a geometric construction of $\tau$-functions for dimer models that unifies these two phenomena.

For finite dimer models, bilinear identities arise from graphical condensation, a method developed by Propp and Kuo \cite{Pro03,Kuo} and closely related to Speyer's interpretation of solutions of the octahedron recurrence as dimer partition functions \cite{Speyer_oct}. For instance, if $A_n$ denotes the number of tilings of the Aztec diamond of order $n$, graphical condensation gives
\[
A_n A_{n-2}=A_{n-1}A_{n-1}+A_{n-1}A_{n-1}=2A_{n-1}^2.
\]
In the language of cluster algebras due to Fomin--Zelevinsky~\cite{FominZelevinskyClusterI}, such identities appear as exchange relations. Conversely, the search for combinatorial formulas for cluster variables in terms of dimer partition functions has led to the discovery of many families of finite dimer models. These include the graphs associated with rank-two cluster algebras by Musiker--Propp \cite{MusikerPropp07}, the pinecone graphs associated with the Gale--Robinson recurrences by Bousquet-M\'elou--Propp--West \cite{BMPW09} and the related constructions using brane tilings by Jeong--Musiker--Zhang \cite{JMZ13}, the snake graphs associated with cluster algebras from surfaces by Musiker--Schiffler and Musiker--Schiffler--Williams \cite{MS10,MSW11}, and various families of subgraphs of the $\operatorname{dP}_3$ brane tiling studied by Zhang \cite{dP315}, Leoni--Musiker--Neel--Turner \cite{dP32014} and Lai--Musiker \cite{dP32017,dungeons}.

The second manifestation of $\tau$-functions arises from the spectral theory of periodic dimer models, developed by Kenyon--Okounkov--Sheffield~\cite{KOS06} and Kenyon--Okounkov~\cite{KO06}. Goncharov--Kenyon \cite{GK13} constructed from periodic dimer models a family of integrable systems called cluster integrable systems; see also Gekhtman--Shapiro--Tabachnikov--Vainshtein~\cite{GSTV} and Fock--Marshakov \cite{FockMarshakov}. Fock's construction of the inverse spectral map~\cite{Foc15} expresses the dimer weights in terms of theta functions on the Jacobian of the spectral curve. The bilinear identity in this setting is Fay's trisecant identity~\cite{Fay73}, which governs the transformation of theta function coordinates under the spider move; see Boutillier--Cimasoni--de Tili\`{e}re~\cite{BCT22} for a detailed exposition.

The purpose of this paper is to give a unified geometric construction of these $\tau$-functions using the determinant of cohomology functor of Knudsen--Mumford~\cite{KnudsenMumford}. The idea of interpreting $\tau$-functions in terms of determinant of cohomology is due to Deligne~\cite{Deligne,DeligneLetter} and appears in the work of Arinkin--Borodin~\cite{ArinkinBorodin}. Our key observation is that boundary conditions for finite dimer models can be encoded by line bundles on the toric surface associated with the Newton polygon of the periodic dimer model. Viewing the periodic Kasteleyn matrix as a morphism of vector bundles on this surface, we twist it by the line bundle encoding the boundary conditions and apply the determinant of cohomology functor. This construction produces a canonical element of the inverse determinant of cohomology of a line bundle on the spectral curve, which we define to be the $\tau$-function. Different ways of computing this element recover its two manifestations as a dimer partition function and as a theta function. Graphical condensation and Fay's identity arise, in turn, as different expressions of the same geometric bilinear identity.

\begin{figure}[htbp]
\noindent\includegraphics{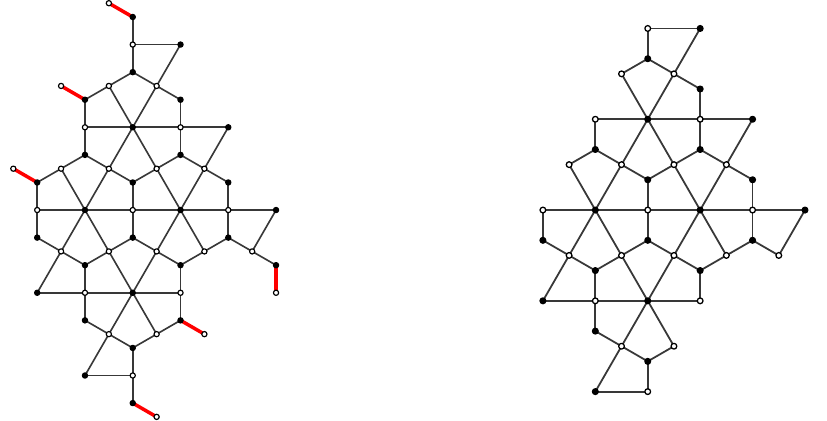}
\caption{A finite dimer model in the $\mathrm{dP}_3$ lattice arising from our construction (left). Removing the six forced dimers in red leaves an AZ graph called an Aztec dragon.}\label{fig:intro-dragon}\end{figure}

The finite graphs arising from our construction are closely related
to the family of AZ graphs introduced by
Berggren--Borodin--George~\cite{BBGastroidals}. These are finite
subgraphs of periodic bipartite planar graphs bounded by simple
closed curves formed by segments of zig-zag paths of the underlying
periodic graph. After removing forced dimers, the finite graphs
associated with line bundles on the toric surface also admit a
boundary description in terms of zig-zag segments, but without
the requirement that the boundary be simple. When the boundary
is simple, the resulting graphs are AZ graphs. For example, on
the square lattice, our construction gives the Aztec diamonds
directly, as there are no forced dimers to remove. However, on the $\operatorname{dP}_3$ lattice, the distinction between
the two constructions is visible in \cref{fig:intro-dragon}.
The graph associated with the line bundle contains six forced
dimers, shown in red, whose removal yields an Aztec dragon
graph introduced by Propp~\cite{Propp-enumeration}, which is an example of AZ graph.

\begin{figure}[htbp]
\noindent\includegraphics{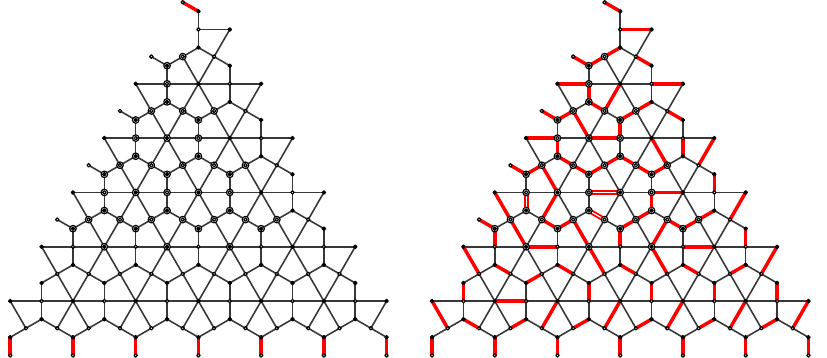}
\caption{A finite dimer model for the $\operatorname{dP}_3$ lattice with overlapping boundaries (left). The vertices that are circled have multiplicity $2$. An example of a multiweb (right).}
\label{fig:dp3-fringed-multiweb}
\end{figure}

Our construction thus provides a natural generalization of
AZ graphs to domains with overlapping boundaries. The vertices of the underlying periodic graph occur in such domains with varying multiplicities, and the natural generalization of perfect matchings on these domains is given by multiwebs in the sense of Kenyon--Ovenhouse~\cite{KenyonOvenhouse}. By their main theorem, the $\tau$-function associated with a domain with overlapping boundary is a multiweb partition function; see Figure~\ref{fig:dp3-fringed-multiweb}.

Finally, we give a geometric method for inverting the finite Kasteleyn
matrix of any dimer model arising from our construction. The method
rests on our realization of the finite Kasteleyn matrix as the map on
first cohomology induced by the Kasteleyn matrix of the underlying
periodic graph. This realization gives a systematic way to derive
double contour integral formulas of the kind obtained by
Berggren--Borodin--George~\cite{BBGastroidals}. We illustrate the method in \cref{sec:aztec-inverse} for the uniform Aztec diamond, where it gives a geometric explanation for the double contour integral formula going back to Johansson~\cite{Joh05a} and generalized by Chhita--Young~\cite{CY14}, Chhita--Johansson~\cite{CJ16}, Berggren-- Borodin~\cite{BB23}, and Boutillier--de~Tili\`ere~\cite{BdT24}. We expect that this geometric method works in general.

\subsection*{Acknowledgements and AI disclosure}
The idea of constructing dimer $\tau$-functions via determinant of cohomology is due to the authors, and so is the derivation of bilinear relations from the cohomological interpretation in certain settings. Details of some proofs have been worked out through conversations with ChatGPT. We also used ChatGPT to
help develop examples, prepare figures, and draft and revise portions of the paper. A.~B. was partially supported by the NSF grant DMS-2450323. A.~B. and T.~G. were also partially supported by the Simons Investigator program.

\section{Main results}\label{sec:main-results}

We first describe how to construct the Kasteleyn matrix of the finite dimer model directly from the
periodic graph. The input is a minimal bipartite torus graph with
positive edge weights and an integer $c_\side$ for each side $\side$ of
its Newton polygon satisfying $\sum_\side c_\side=0$. 

\subsection{Conventions}
Whenever it makes sense, we use
\[
V(\cdot),\qquad B(\cdot),\qquad W(\cdot),\qquad
E(\cdot),\qquad F(\cdot)
\]
to denote the sets of vertices, black vertices, white vertices, edges
and faces respectively of $\cdot$.

A line segment or vector in $\RR^2$ is called \emph{primitive} if its endpoints are lattice points and it contains no other lattice points. We denote by $|\cdot|_\ZZ$ the \emph{lattice length} of a vector or a line segment whose endpoints are lattice points, \emph{i.e.} the number of primitive vectors or line segments contained in it.

\subsection{Minimal bipartite graphs on a torus}\label{sec:min_bip_graphs}

Let $\torus:=\RR^2/\ZZ^2$ be the torus with quotient map \(\pi:\RR^2\to\torus\). Let $R$ be a fundamental rectangle for
$\pi:\RR^2\to\torus$ and let $\gamma_z,\gamma_w$ be the oriented sides of $R$ which we identify with the corresponding cycles in $\torus$. We use the basis $[\gamma_z],[\gamma_w]$ to identify $H_1(\torus,\ZZ)$ with $\ZZ^2$. 

Let $\graph$ be a bipartite graph embedded in $\torus$ such that every face is an open disk and let
\[
\widetilde\graph:=\pi^{-1}(\graph)\subset\RR^2
\]
be the corresponding periodic graph in the plane. Throughout, we assume that $\graph$ is minimal in the sense of Goncharov--Kenyon~\cite{GK13}. We use the same letters for objects in $\graph$ and their lifts to the universal cover $\widetilde\graph$, distinguishing objects in $\widetilde \graph$ by a tilde.

An \emph{edge weight} on $\graph$ is a function
\[
\wt:E(\graph)\rightarrow\Rpos.
\]
Two edge weights $\wt_1$ and $\wt_2$ on $\graph$ are said to be \emph{gauge equivalent} if there exists a function 
\[
g:V(\graph) \to \Rpos
\]
such that for every edge $\e = \bl \wh$, we have
\[
\wt_1(\e) = g(\bl)^{-1} \wt_2(\e) g(\wh).
\]
A \emph{Kasteleyn sign} on $\graph$ is a function
\[
\kappa:E(\graph)\rightarrow\{\pm1\}
\]
such that for every face \(\f\in F(\graph)\),
\[
\prod_{\e\in\partial\f}\kappa(\e)
=
(-1)^{\frac{|\partial\f|}{2}+1}.
\]

A \emph{zig-zag path} in $\graph$ or $\widetilde \graph$ is an oriented path that turns maximally right at black vertices and maximally left at white vertices. We denote the set of zig-zag paths in $\graph$ (resp. $\widetilde \graph$) by $\zz$ (resp. $\widetilde \zz$). Zig-zag paths in $\graph$ are cycles whereas zig-zag paths in $\widetilde \graph$ are bi-infinite paths. Every $\alpha \in \zz$ lifts to an infinite family of ``parallel'' zig-zag paths in $\graph$. Given $\widetilde \alpha \in \widetilde\zz$, we denote by $\alpha := \pi(\widetilde \alpha) \in \zz$.

The \emph{medial graph} $\graph^\times$ (resp. $\widetilde \graph^\times$) has a vertex at the midpoint of each edge of $\graph$ (resp. $\widetilde \graph$) and an edge at each corner of a face joining the midpoints of the two edges bounding the corner. A \emph{medial strand} is a maximal directed path that exits each four-valent medial vertex along the edge opposite the one on which it entered. Sending a zig-zag path to the strand that visits the midpoints of its successive edges gives a bijection between zig-zag paths and medial strands.

Since $\alpha \in \zz$ is a cycle, it determines a homology class
\[
[\alpha]\in H_1(\torus,\ZZ)\cong\ZZ^2.
\]
The unique convex lattice polygon $N\subset\RR^2$, defined modulo
translations, whose boundary vectors are
\[
\{[\alpha]:\alpha\in \zz\}
\]
in counterclockwise cyclic order is called the \emph{Newton polygon} of
$\graph$.

Throughout, by an edge of $N$, we mean a side of $N$ rather than a primitive line segment along its boundary.
For each $\side\in E(N)$, let $\side^\perp\in\ZZ^2$
denote the inward normal vector to $\side$ having
the same lattice length as $\side$. For $\alpha \in \zz$, we denote by $\side(\alpha)$ the edge of $N$ containing $[\alpha]$.

\subsection{Dimer covers}\label{sec:dimer-covers}

A \emph{dimer cover} of $\graph$ is a subset $M \subset E(\graph)$ such that each vertex is used exactly once. The \emph{weight} of a dimer cover $M$ is defined as
\[
\wt(M):=\prod_{\e \in M} \wt(\e).
\]

We view each dimer cover as a $1$-chain on $\graph$ where each edge is oriented from black to white. Let $M_0$ be a fixed reference dimer cover of $\graph$. Then $M-M_0$ is a cycle in $\graph$ and therefore determines a homology class $[M-M_0] \in H_1(\torus,\ZZ)$. For minimal graphs, the Newton polygon $N$ coincides, modulo translation, with
\[
\convHull\{[M-M_0] \in \RR^2: \text{$M$ is a dimer cover of $\graph$}\};
\]
see \cite[Theorem~3.12]{GK13}.

There is a unique dimer cover $M_v$ associated to each vertex of $N$ called an \emph{extremal dimer cover}~\cite{Broomhead,GK13}. It can be constructed explicitly as follows. By minimality of $\graph$, the cyclic order of zig-zag paths around any black (resp. white) vertex is the same (resp. opposite) as that of the corresponding edges of $N$. In particular, the vertex $v$ determines a pair of consecutive zig-zag paths $\alpha,\beta$ around each vertex $\vert$ by the condition that $\side(\alpha)<v<\side(\beta)$ in counterclockwise cyclic order around $N$. The edge of $M_v$ incident to $\vert$ is the edge contained in both $\alpha$ and $\beta$.

\subsection{The side-valued Abel map}\label{sec:side-valued-abel}

Following~\cite{GGK22}, we introduce two variants of Fock's discrete Abel map~\cite{Foc15}. For
$
c=(c_\side)_{\side \in E(N)}\in\ZZ^{E(N)},
$
we write $c_\side$ for its $\side$-coordinate and define its \emph{degree}
\[
\deg(c):=\sum_{\side \in E(N)} c_\side.
\]
Fix a reference face $\widetilde\f_0\in F(\widetilde\graph)$. We define the
\emph{side-valued Abel map}
\[
\dabel:
V(\widetilde\graph)\sqcup F(\widetilde\graph)
\rightarrow
\ZZ^{E(N)}
\]
by the following local rule:
\begin{enumerate}
    \item Normalize by setting
$
\dabel(\widetilde\f_0)=0.
$
\item For a black vertex $\widetilde\bl$ separated from a face $\widetilde\f$ by the medial strand corresponding to a zig-zag path $\widetilde\alpha$, 
\[
\dabel(\widetilde\bl) = \dabel(\widetilde\f)+\delta_{\side(\alpha)}.
\]
\item For a white vertex $\widetilde\wh$ separated from a face $\widetilde\f$ by the medial strand corresponding to a zig-zag path $\widetilde\alpha$, 
\[
\dabel(\widetilde\wh) = \dabel(\widetilde\f)-\delta_{\side(\alpha)}.
\]
\end{enumerate}
Here, $\delta_\side\in \ZZ^{E(N)}$ denotes the basis vector corresponding to $\side$. In particular, 
\begin{equation}\label{eq:deg_sabel}
\deg(\dabel(\widetilde\wh))=-1,\qquad \deg(\dabel(\widetilde\bl))=1.
\end{equation}

We also define the \emph{modified side-valued Abel map}
\[
\dabel^\circ(\widetilde{\vert})
:=
\begin{cases}
\dabel(\widetilde\wh),
&\text{if } 
\widetilde{\vert}=\widetilde\wh\in W(\widetilde\graph),
\\
\dabel(\widetilde\bl)
-
\sum_{{ \widetilde\alpha:
\widetilde\bl\in\widetilde\alpha
}}
\delta_{{\side(\alpha)}}
,
&
\text{if } \widetilde{\vert}=\widetilde\bl\in B(\widetilde\graph),
\end{cases}
\]
where the sum is over zig-zag paths $\widetilde\alpha \in \widetilde \zz$ containing $\widetilde\bl$ and $\delta_{\side(\alpha)}$ is the vector whose $\side(\alpha)$-coordinate is $1$ and all other coordinates are $0$.

Let \(\widetilde\e=\widetilde\bl\widetilde\wh\) be an edge of \(\widetilde\graph\) and let \(\widetilde\alpha,\widetilde\beta\) be the two zig-zag paths containing \(\widetilde\e\). Then
\begin{equation}\label{eq:side_abel_local}
\dabel^\circ(\widetilde\wh)-\dabel^\circ(\widetilde\bl)
=
\sum_{{
\widetilde\bl\in\widetilde\gamma,
\widetilde\gamma\neq\widetilde\alpha,\widetilde\beta
}}
\delta_{{\side(\gamma)}}
 \geq 0,
\end{equation}
where the inequality is componentwise. In particular,~\eqref{eq:side_abel_local} shows that unlike $(\dabel(\widetilde{\vert}))_{\side(\alpha)}$, the modified map $(\dabel^\circ(\widetilde{\vert}))_{\side(\alpha)}$ is constant on all vertices in $\widetilde \alpha$. 

\subsection{AZ partition functions}\label{sec:AZ_partition_functions}
Let 
\[
\ZZ^{E(N)}_0:=\left\{c \in \ZZ^{E(N)} : \deg(c)=0\right\}.
\]
Fix $c\in\ZZ^{E(N)}_0$. 

For
$
\widetilde{\vert}
\in
V(\widetilde\graph)
$, define the \emph{cyclic sign sequence}
\[
\sign(\widetilde{\vert})
:=
(
\sign_{\side}(\widetilde{\vert})
)_{\side\in E(N)},
\]
where
\[
\sign_{\side}(\widetilde{\vert})
:=
\begin{cases}
+,
& \text{if}~
\dabel^\circ(\widetilde{\vert})
_\side \geq c_\side,
\\
-,
&
\text{if}~
\dabel^\circ(\widetilde{\vert})_\side < c_\side.
\end{cases}
\]

\begin{definition}

Let $C_N$ be the cycle graph with vertices indexed by
$E(N)$ and with edges indexed by $V(N)$, and with the
natural incidence relation. For
$
\widetilde{\vert}
\in
V(\widetilde\graph)
$, we define the \emph{$+$-subgraph}
\[
\Delta(\widetilde{\vert}) \subseteq C_N
\]
of $\widetilde{\vert}$ to be the induced subgraph with vertices the sides $\side$ for which $\sign_{\side}(\widetilde{\vert})=+.
$ 
\end{definition}

\begin{figure}[htbp]
\noindent\includegraphics{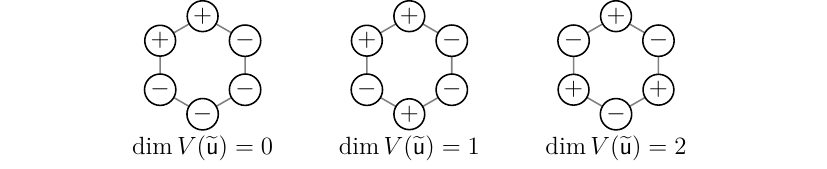}
\caption{Each node represents a side of the Newton polygon. The $+$-signs form one, two and three connected components respectively.
Only the last two vertices contribute to the finite Kasteleyn matrix.}
\label{fig:cyclic-sign-ranks}
\end{figure}

Let
$
\pi_0(\Delta(\widetilde{\vert}))
$
denote the set of connected components of
$\Delta(\widetilde{\vert})$. We associate to $\widetilde{\vert}$ the vector space
\begin{equation}\label{eq:sign-space}
V(\widetilde{\vert})
:= \widetilde H_0(\Delta(\widetilde{\vert}))
=
\left\{
\sum_{I\in\pi_0(\Delta(\widetilde{\vert}))}
a_I I \in \CC^{\pi_0(\Delta(\widetilde{\vert}))} :
\sum_I a_I=0
\right\}
\end{equation}
of dimension equal to the number of connected components minus one. \Cref{fig:cyclic-sign-ranks} illustrates the rule for a hexagonal Newton polygon.

Let $I_0,I_1,\dots,I_r$ denote connected components of $\Delta(\widetilde{\vert})$. Then 
\begin{equation}\label{eq:bais}
I_1-I_0,\dots,I_r-I_0
\end{equation}
is a basis for $V(\widetilde{\vert})$.

\begin{lemma}\label{lem:edge-subgraph-inclusion}
Let $\widetilde\e=\widetilde\bl\widetilde\wh$ be an edge of $\widetilde\graph$. Then
\[
\Delta(\widetilde{\bl})
\subseteq
\Delta(\widetilde{\wh}).
\]
\end{lemma}
\begin{proof}
By
\eqref{eq:side_abel_local}, for every edge $\side \in E(N)$,
\[
(\dabel^\circ(\widetilde\wh)
-
\dabel^\circ(\widetilde\bl))_\side
\geq 0,
\]
and therefore
$
\Delta(\widetilde{\bl})
\subseteq
\Delta(\widetilde{\wh}).
$
\end{proof}

Fix an edge $\widetilde\e = \widetilde\bl \widetilde\wh$ of $\widetilde\graph$. By~\cref{lem:edge-subgraph-inclusion}, every component $I$ of $\Delta(\widetilde{\bl})$ is contained in a unique component of
$\Delta(\widetilde{\wh})$. Thus we obtain a map
\begin{equation}\label{eq:interval-map}
\phi_{\widetilde\e}:
\pi_0(\Delta(\widetilde{\bl}))
\rightarrow
\pi_0(\Delta(\widetilde{\wh})), \qquad I \mapsto (\text{component of $\Delta(\widetilde{\wh})$ containing}~I),
\end{equation}
which induces a linear map
\begin{equation}\label{eq:edge-sign-map}
(\phi_{\widetilde\e})_*:
V(\widetilde\bl)
\rightarrow
V(\widetilde\wh),\qquad 
\sum_I a_I I
\mapsto 
\sum_I a_I\phi_{\widetilde\e}(I).
\end{equation}

Let 
\[
\mathcal V_B:=\bigoplus_{\widetilde\bl\in B(\widetilde\graph)}
V(\widetilde\bl),\qquad \mathcal V_W:=\bigoplus_{\widetilde\wh\in W(\widetilde\graph)}
V(\widetilde\wh).
\]

\begin{definition}
    The \emph{AZ Kasteleyn matrix} associated to $c$ is the block matrix
    \begin{equation}\label{eq:AZ-kasteleyn-combinatorial}
\kast^\AZ:
\mathcal V_B
\rightarrow
\mathcal V_W,
\end{equation}
with blocks defined by
\begin{equation}\label{eq:AZ-block}
(
\kast^\AZ
)_{\widetilde\wh\widetilde\bl}
:=
\sum_{\widetilde\e=\widetilde\bl\widetilde\wh}
\wt(\e)\kappa(\e)
(\phi_{\widetilde\e})_*,
\end{equation}
where the sum is over all edges $\widetilde\e$ of $\widetilde\graph$ with endpoints $\widetilde\bl,\widetilde\wh$ and $\e := \pi(\widetilde\e)$; cf. the definitions in Section~\ref{sec:min_bip_graphs}.
\end{definition}

The constructions above apply to an arbitrary Newton polygon $N$.
For the remainder of the paper, we impose the following assumption on $N$.

\begin{assumption}\label{ass:Newton-polygon}
Every side of $N$ is a primitive lattice segment, and the toric
surface associated with $N$ is smooth. Under the first condition, the second condition is equivalent to requiring that every pair of consecutive sides
$\side_1,\side_2$ in counterclockwise order satisfies
\[
\det(\side_1,\side_2)=1;
\]
see, for example, \cite[Theorem~3.1.19]{CLSToric}.
\end{assumption}

We expect our results to hold without this assumption with no
changes to the statements. The proofs would,
however, require working with toric stacks as in \cite{TWZKasteleyn, GGK22}, leading to additional algebro-geometric technicalities. The class of polygons we consider is still infinite and includes the square lattice, $\mathrm{dP}_2$ and
$\mathrm{dP}_3$ examples.

We will prove in Section~\ref{sec:tau-and-AZ} that $\kast^\AZ$ is a finite square matrix. 

\begin{definition}
Let $\widetilde\graph^\AZ$ denote the subgraph of
$\widetilde\graph$ induced by the vertices $\widetilde\vert$ for which
$\dim V(\widetilde\vert)\neq 0$; we call it the \emph{support subgraph}.
\end{definition}

\begin{definition}
    We define the \emph{AZ partition function} associated to $c$ by
    \[
    Z^\AZ:= |\det \kast^\AZ|
    \]
    in the basis for $\mathcal V_B$ and $\mathcal V_W$ defined as in~\eqref{eq:bais}.
\end{definition}
A different choice of $I_0$ changes the determinant by a sign, and therefore $Z^\AZ$ does not depend on this choice.

The AZ partition function is a partition function for multiwebs. A \emph{multiweb} $M$ is an assignment of nonnegative integer
multiplicities $M_{\widetilde\e}$ to the edges of
$\widetilde\graph$ such that
\[
\sum_{\widetilde\e\ni\widetilde\vert}M_{\widetilde\e}
=\dim V(\widetilde\vert)
\]
for every $\widetilde\vert \in V(\widetilde \graph)$. Define the \emph{weight} of a multiweb to be
\[
\wt(M):=\prod_{\widetilde\e\in E(\widetilde\graph)}
\wt(\pi(\widetilde\e))^{M_{\widetilde\e}}.
\]

\begin{theorem}[Kenyon--Ovenhouse~{\cite[Theorem~3]{KenyonOvenhouse}}]
The AZ partition function
\[
Z^\AZ=\left|\sum_{\text{multiwebs}~M}a(M)\wt(M)\right|,
\]
for some coefficients $a(M) \in \RR$.
\end{theorem}

\begin{remark}
We do not know a combinatorial formula for the coefficients
$a(M)$ for general graphs, or whether an overall sign can be chosen so that they are all
nonnegative. In work in progress~\cite{BBGnew}, we obtain
$a(M)=2^{\ell(M)}$ for (explicitly defined) admissible multiwebs $M$ and 0 for nonadmissible ones in the $\operatorname{dP}_3$ model, where $\ell(M)$ is the number of loops in $M$. The same loop weight appears in Kenyon--Pemantle's double-dimer formula for the hexahedron recurrence~\cite{KenyonPemantleHex} and in Lai--Musiker's formula for a one-parameter family of self-intersecting
boundaries in Model~4 of $\operatorname{dP}_3$~\cite{dungeons}.
\end{remark}

\subsection{The combinatorial bilinear identity}

Our main result is the following bilinear identity for AZ partition functions which generalizes Kuo condensation~\cite{Kuo}. Recall from Section~\ref{sec:dimer-covers} that $M_v$ denotes the extremal dimer cover of $\graph$ associated to the vertex $v \in V(N)$.

\begin{theorem}[Combinatorial bilinear identity] \label{thm:bilinear_combinatorial}
Let $c \in \ZZ_0^{E(N)}$ and let $\alpha_1,\alpha_2,\alpha_3,\alpha_4 \in \zz$ be four zig-zag paths such that the corresponding edges of $N$ appear in counterclockwise cyclic order. For $i<j$, let
\[
c_{ij}:=c+\delta_{\side(\alpha_i)}+\delta_{\side(\alpha_j)}-\delta_{\side(\alpha_1)}-\delta_{\side(\alpha_3)},
\]
and let $Z_{ij}^\AZ$ denote the AZ partition function associated to $c_{ij}$. Then
\begin{equation}\label{eq:bilinear_scalar}
Z_{13}^\AZ Z_{24}^\AZ = \wt(M_{12}) \wt(M_{34}) Z_{12}^\AZ Z_{34}^\AZ+\wt(M_{14})\wt(M_{23}) Z_{14}^\AZ Z_{23}^\AZ,
\end{equation}
where
\[
M_{ij}:=\begin{cases} M_v, &\text{if $\side(\alpha_i) \cap \side(\alpha_j)=v \in V(N)$},\\
\varnothing, &\text{if $\side(\alpha_i) \cap \side(\alpha_j)=\varnothing$.}
\end{cases}
\]
By convention, $\wt(\varnothing)=1$.
\end{theorem}

Here $c_{13}=c$. Each of the other five boundary conditions is obtained
by moving the indicated zig-zag paths by one step. A pair of selected sides
contributes a coefficient only if the corresponding sides of $N$ meet, in which case their
common vertex specifies the extremal matching on the torus graph.

\subsection{The \texorpdfstring{$\tau$}{τ}-function on the spectral curve}

Let $\ts$ be the toric surface associated with $N$, which is smooth by
\cref{ass:Newton-polygon}. The \emph{spectral curve} $\curve$ is the
closure in $\ts$ of the zero locus of the determinant of the periodic
Kasteleyn matrix in the dense torus. For each side $\side$ of $N$, let
$\nu_\side$ denote the \emph{marked point} where $\curve$ meets the
corresponding toric boundary divisor.

Following George--Goncharov--Kenyon~\cite{GGK22}, we use the boundary
data $c$ to extend the periodic Kasteleyn matrix to a morphism of
vector bundles on $\ts$. This gives an exact sequence
\begin{equation}\label{eq:SES_main_res}
0 \rightarrow \mathcal E_c \xrightarrow{\kast} \mathcal F_c
  \rightarrow i_*\mathscr L_c \rightarrow 0,
\end{equation}
where $i:\curve\hookrightarrow\ts$ is the inclusion and $\mathscr L_c$
is a line bundle on $\curve$.

We will show in \cref{lem:Mscr_acyclic} that the line bundle $\mathscr L_c$ is acyclic, i.e. $H^0(\curve,\mathscr L_c)=H^1(\curve,\mathscr L_c)=0$. Therefore, its inverse determinant
of cohomology has a canonical trivialization
\[
\det H^\bullet(\curve,\mathscr L_c)^{-1}\cong\CC.
\]
The \emph{$\tau$-function} is the element corresponding to $1$ under
this trivialization.

To relate this definition to the finite dimer model of
\cref{sec:AZ_partition_functions}, consider the map
\[
H^1(\kast)\colon H^1(\ts,\mathcal E_c)\rightarrow
                  H^1(\ts,\mathcal F_c).
\]
The long exact sequence of~\eqref{eq:SES_main_res} and the acyclicity
of $\mathscr L_c$ show that $H^1(\kast)$ is an isomorphism.
The coordinates of~\eqref{eq:sign-space}--\eqref{eq:bais} identify
its source and target with $\mathcal V_B$ and $\mathcal V_W$,
respectively. In these coordinates, $H^1(\kast)$ is precisely the
finite Kasteleyn matrix $\kast^\AZ$.

Thus, under the resulting identifications of determinant lines, the
$\tau$-function has the following three representations.
\begin{equation}\label{eq:resps_tau_table-1}
\begin{array}{l|c|c}
\text{representation}
  & \text{determinant line}
  & \text{$\tau$-function} \\
\hline
\text{spectral curve}
  & \det H^\bullet(\curve,\mathscr L_c)^{-1}
  & 1 \\[2pt]
\text{toric cohomology}
  & \det H^1(\ts,\mathcal E_c)^{-1}\otimes\det H^1(\ts,\mathcal F_c)
  & \det H^1(\kast) \\[2pt]
\text{finite dimer model}
  & \det\mathcal V_B^{-1}\otimes\det\mathcal V_W
  & \det\kast^\AZ
\end{array}
\end{equation}

The following theorem is proved in \cref{sec:bilinear-fay}.

\begin{theorem}
Under the identifications in~\eqref{eq:resps_tau_table-1},
the combinatorial bilinear identity~\eqref{eq:bilinear_scalar}
is Fay's trisecant identity on $\curve$.
\end{theorem}

\subsection{Examples}

There is a geometric way to compute the dimensions of the spaces
$V(\widetilde\vert)$ without drawing their $+$-subgraphs
vertex by vertex, which is more convenient for computing examples. For $\side\in E(N)$, let $\widetilde\beta_\side$ denote the zig-zag path at which $\dabel(\cdot)_\side$ changes between $c_\side-1$ and $c_\side$. Equivalently, $\widetilde\beta_\side$ is defined by the condition that
\[
(\dabel^\circ(\widetilde\vert))_\side=c_\side-1
\]
for vertices $\widetilde\vert$ lying on $\widetilde\beta_\side$. Then
\[
\sign_{\side}(\widetilde{\vert})=
\begin{cases}
+,
&\text{if $\widetilde\vert$ lies strictly to the left of
$\widetilde\beta_\side$},\\
-,
&\text{if $\widetilde\vert$ lies weakly to the right of $\widetilde\beta_\side$}.
\end{cases}
\]

For each $\side$, let $H_\side^+$ be the open region strictly to the left
of $\widetilde\beta_\side$ and let $H_\side^-$ be the closed region weakly to the right of $\widetilde\beta_\side$. The intersections
\[
\mathcal R_\sigma
:=
\bigcap_{\side\in E(N)} H_\side^{\sigma_\side},
\qquad
\sigma\in\{+,-\}^{E(N)},
\]
partition the plane into regions (which need not be two-dimensional). All vertices $\cdot$ in $\mathcal R_\sigma$ have the same cyclic sign sequence
$\sigma$ and, therefore, for a fixed $\sigma$, $V(\cdot)$ has the same dimension. Thus the dimensions can be computed once for each region rather than computing the $+$-subgraph separately at every vertex, and the support subgraph $\widetilde \graph^\AZ$ is the subgraph of $\widetilde\graph$
induced by the vertices lying in
\[
\bigcup_{\sigma\in\{+,-\}^{E(N)}: |\pi_0(\Delta(\sigma))|\geq 2}\mathcal R_\sigma,
\]
where $\Delta(\sigma)$ denotes the $+$-subgraph defined by $\sigma$.

\subsubsection{The square lattice}\label{Sec:eg:square}

\newcommand{\AZtwoEdges}[1]{%
  \foreach \i in {0,1} {%
    \foreach \j in {0,1,2} {%
      \ifnum\j<2
        \draw[#1] (\i,\j) -- ({\i-.5},{\j+.5});
        \draw[#1] (\i,\j) -- ({\i+.5},{\j+.5});
      \fi
      \ifnum\j>0
        \draw[#1] (\i,\j) -- ({\i-.5},{\j-.5});
        \draw[#1] (\i,\j) -- ({\i+.5},{\j-.5});
      \fi
    }%
  }%
}

\newcommand{\AZtwoGray}{%
  \AZtwoEdges{azgray}%
  \foreach \i in {0,1} {%
    \foreach \j in {0,1,2} {%
      \node[azgrayb] at (\i,\j) {};
    }%
  }%
  \foreach \i in {0,1,2} {%
    \foreach \j in {1,2} {%
      \node[azgrayw] at ({\i-.5},{\j-.5}) {};
    }%
  }%
}

\newcommand{\AZtwoFull}{%
  \begin{tikzpicture}[scale=.74,azinline]
    \AZtwoEdges{azactive}%
    \foreach \i in {0,1} {%
      \foreach \j in {0,1,2} {%
        \node[bvert] at (\i,\j) {};
      }%
    }%
    \foreach \i in {0,1,2} {%
      \foreach \j in {1,2} {%
        \node[wvert] at ({\i-.5},{\j-.5}) {};
      }%
    }%
  \end{tikzpicture}%
}

\newcommand{\AZsingleSquare}{%
  \begin{tikzpicture}[scale=.74,azinline]

    \draw[azactive] (-.5,.5) -- (0,1); 
    \draw[azactive] ( .5,.5) -- (0,1); 
    \draw[azactive] (-.5,.5) -- (0,0); 
    \draw[azactive] ( .5,.5) -- (0,0); 
 
    \node[azweight,anchor=south east] at (-.32,.77) {$b$};
    \node[azweight,anchor=south west] at ( .32,.77) {$c$};
    \node[azweight,anchor=north east] at (-.32,.23) {$a$};
    \node[azweight,anchor=north west] at ( .32,.23) {$d$};
    \node[bvert] at (-.5,.5) {};
    \node[bvert] at ( .5,.5) {};
    \node[wvert] at (0,1) {};
    \node[wvert] at (0,0) {};
  \end{tikzpicture}%
}

\newcommand{\AZtwoSquare}[2]{%
  \begin{tikzpicture}[scale=.74,azinline]
    \AZtwoGray
    \begin{scope}[shift={(#1,#2)}]
      \draw[azactive] (0,0) -- (-.5,.5); 
      \draw[azactive] (0,0) -- ( .5,.5); 
      \draw[azactive] (0,1) -- (-.5,.5); 
      \draw[azactive] (0,1) -- ( .5,.5); 
      \node[azweight,anchor=north east] at (-.32,.23) {$c$};
      \node[azweight,anchor=north west] at ( .32,.23) {$b$};
      \node[azweight,anchor=south east] at (-.32,.77) {$d$};
      \node[azweight,anchor=south west] at ( .32,.77) {$a$};
      \node[bvert] at (0,0) {};
      \node[bvert] at (0,1) {};
      \node[wvert] at (-.5,.5) {};
      \node[wvert] at ( .5,.5) {};
    \end{scope}
  \end{tikzpicture}%
}

\begin{figure}[t]
\noindent\includegraphics{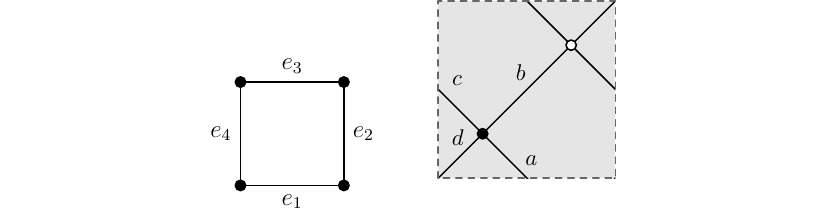}
\caption{The unit-square Newton polygon $N$ (left) and the smallest
fundamental domain of the square lattice (right).}
\label{fig:square-fundamental-newton}
\end{figure}

\begin{figure}
\noindent\includegraphics{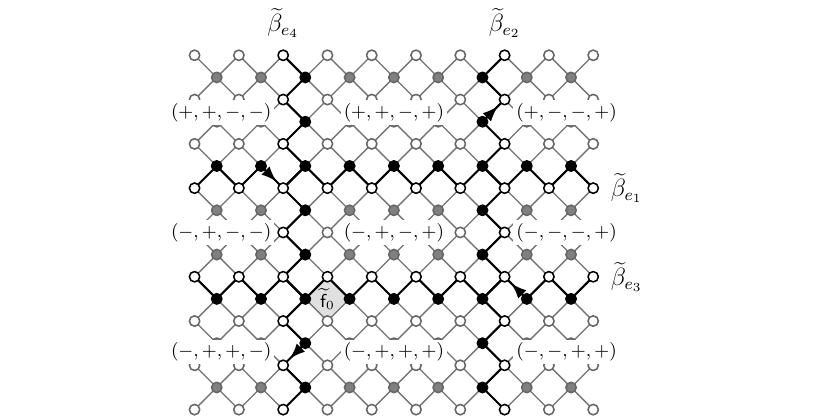}
\caption{The regions determined by the four zig-zag paths for
$c=(3,-3,0,0)$. The central region has $+$-subgraph with two components and hence
$\dim V(\widetilde{\mathsf u})=1$ while all other regions have
one component and hence $\dim V(\widetilde{\mathsf u})=0$.}
\label{fig:square-AZ-c3-regions}
\end{figure}

\begin{figure}
\noindent\includegraphics{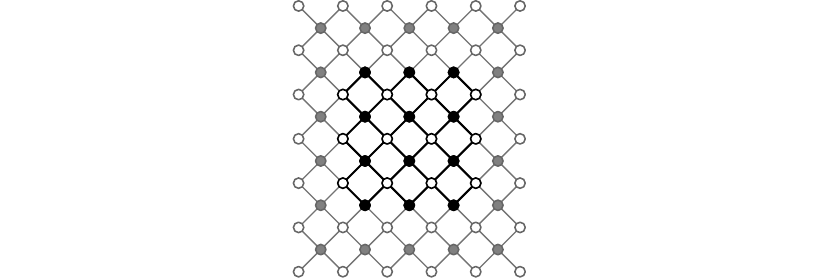}
\caption{The support of the AZ Kasteleyn matrix for $c=(3,-3,0,0)$. The vertices drawn in black (resp. gray) have $\dim V(\widetilde{\mathsf u})=1$ (resp. $0$). Thus $\widetilde \graph^\AZ$ is the Aztec diamond of order $3$.}
\label{fig:square-AZ-c3}
\end{figure}

Consider the smallest fundamental domain for the square lattice shown in \cref{fig:square-fundamental-newton}(right) whose Newton polygon is the unit-square shown in \cref{fig:square-fundamental-newton}(left). The graphs $\widetilde \graph^\AZ$ that arise are the Aztec diamonds. For example, when $c=(c_{\side_1},c_{\side_2},c_{\side_3},c_{\side_4})=(3,-3,0,0)$, the regions are as in \cref{fig:square-AZ-c3-regions}, and we obtain the Aztec diamond of order $3$ shown in \cref{fig:square-AZ-c3}.

We now illustrate the combinatorial bilinear identity using two examples. First, let us take $c=(0,0,0,0)$ and 
\[
c_{ij} = (-1,0,-1,0)+\delta_{\side_i}+\delta_{\side_j}.
\]
Let $\widetilde \graph^\AZ_{ij}$ denote the corresponding support subgraphs. They are
\[
\widetilde \graph^\AZ_{12}=\widetilde \graph^\AZ_{13}=\widetilde \graph^\AZ_{14}=\widetilde \graph^\AZ_{23}=\widetilde \graph^\AZ_{34}=\varnothing,\qquad
\widetilde \graph^\AZ_{24}=\AZsingleSquare.
\]
The bilinear identity becomes
\[
Z_{13}^{\AZ}Z_{24}^{\AZ}=1 \cdot (ac+bd)= ac\cdot 1\cdot 1+bd \cdot 1 \cdot 1=ac Z_{12}^\AZ Z_{34}^\AZ+bd Z_{14}^\AZ Z_{23}^\AZ.
\]

Next, let us take $c=(2,-2,0,0)$ and
\[
c_{ij}=(1,-2,-1,0)+\delta_{\side_i}+\delta_{\side_j}.
\]
Let $\widetilde\graph^\AZ_{ij}$ denote the corresponding support subgraphs. They are
\[
\begin{aligned}
\widetilde\graph^\AZ_{13}&=\AZtwoFull,
&\qquad \widetilde\graph^\AZ_{24}&=\varnothing,\\[1em]
\widetilde\graph^\AZ_{12}&=\AZtwoSquare{0}{1},
&\qquad \widetilde\graph^\AZ_{14}&=\AZtwoSquare{1}{1},\\[1em]
\widetilde\graph^\AZ_{23}&=\AZtwoSquare{0}{0},
&\qquad \widetilde\graph^\AZ_{34}&=\AZtwoSquare{1}{0}.
\end{aligned}
\]
Here $\widetilde\graph^\AZ_{13}$ is an Aztec diamond of order $2$ and the
remaining four nonempty graphs are its four corner squares, shown in black
against the full Aztec diamond in gray. By Stanley's formula as in Boutillier--de Tilière~\cite[Corollary~20]{BdT24},
the partition function of the Aztec diamond of order $n$
with these weights is $(ac+bd)^{\binom{n+1}{2}}$. The bilinear identity becomes
\[
\begin{aligned}
Z_{13}^\AZ Z_{24}^\AZ
&=(ac+bd)^3\cdot1\\
&=ac(ac+bd)(ac+bd)+bd\,(ac+bd)(ac+bd)\\
&=acZ_{12}^\AZ Z_{34}^\AZ+bd\,Z_{14}^\AZ Z_{23}^\AZ.
\end{aligned}
\]

\subsubsection{The $\operatorname{dP}_3$ lattice}

\begin{figure}[t]
\noindent\includegraphics{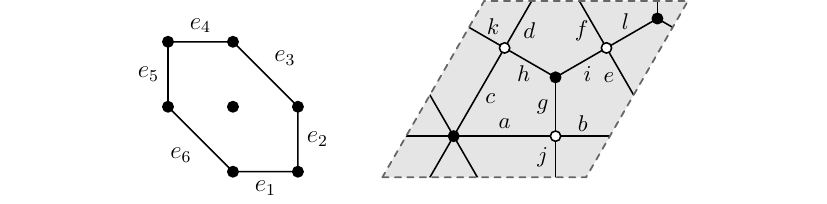}
\caption{The Newton polygon $N$ (left) and a fundamental domain of the $\mathrm{dP}_3$ lattice (right).}
\label{fig:dp3-fundamental-newton}
\end{figure}

\begin{figure}[t]
\noindent\includegraphics{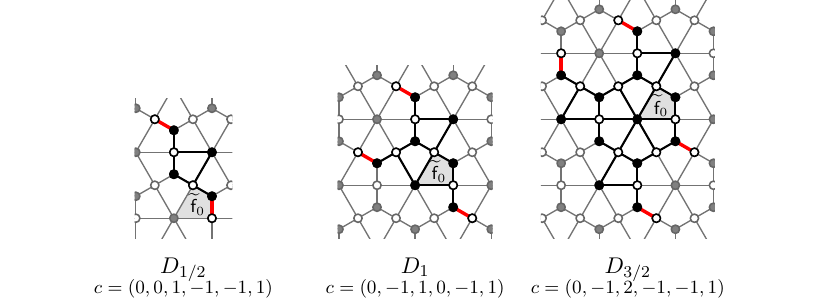}
\caption{The supports of the AZ Kasteleyn matrices for $c=(0,0,1,-1,-1,1)$, $(0,-1,1,0,-1,1)$, and $(0,-1,2,-1,-1,1)$, from left to right. Black and gray indicate vertices of dimension $1$ and $0$, respectively. The reference face satisfies $\bm S(\widetilde{\mathsf f}_0)=0$. Removing the $2$, $3$, and $4$ forced pairs gives the Aztec dragons $D_{1/2},D_1,D_{3/2}$, respectively; the forced matching edges are shown in red.}
\label{fig:dp3-dragons}
\end{figure}

Consider the $\operatorname{dP}_3$ lattice shown in \cref{fig:dp3-fundamental-newton}(right) with Newton polygon shown in \cref{fig:dp3-fundamental-newton}(left). For this example, our framework recovers the graphs that were studied in great detail by Lai--Musiker~\cite{dP32017}. For instance, \cref{fig:dp3-dragons} shows the values of $c$ that produce the first three Aztec Dragons~\cite{Ciucupowers,CY10, Propp-enumeration} in \cite[Figure~14]{dP32017}. For a larger dragon and a comparison with the zig-zag boundary construction, see \cref{fig:intro-dragon}.

\begin{figure}[ht]
\noindent\includegraphics{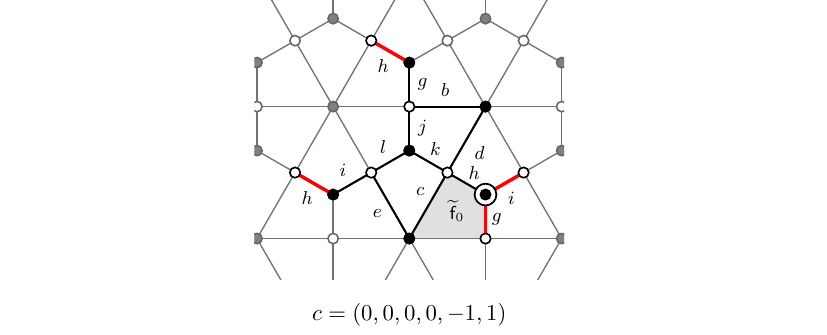}
\caption{The AZ support for $c=(0,0,0,0,-1,1)$. The circled black vertex has dimension $2$. All other active vertices have dimension $1$, and gray vertices have dimension $0$. The four forced edges are shown in red.}
\label{fig:dp3-dimension-two}
\end{figure}

The $\operatorname{dP}_3$ lattice is the smallest example where we get genuine multiwebs. For example, when $c=(0,0,0,0,-1,1)$, we obtain the graph shown in \cref{fig:dp3-dimension-two}.

\begin{figure}[ht]
\centering
\includegraphics{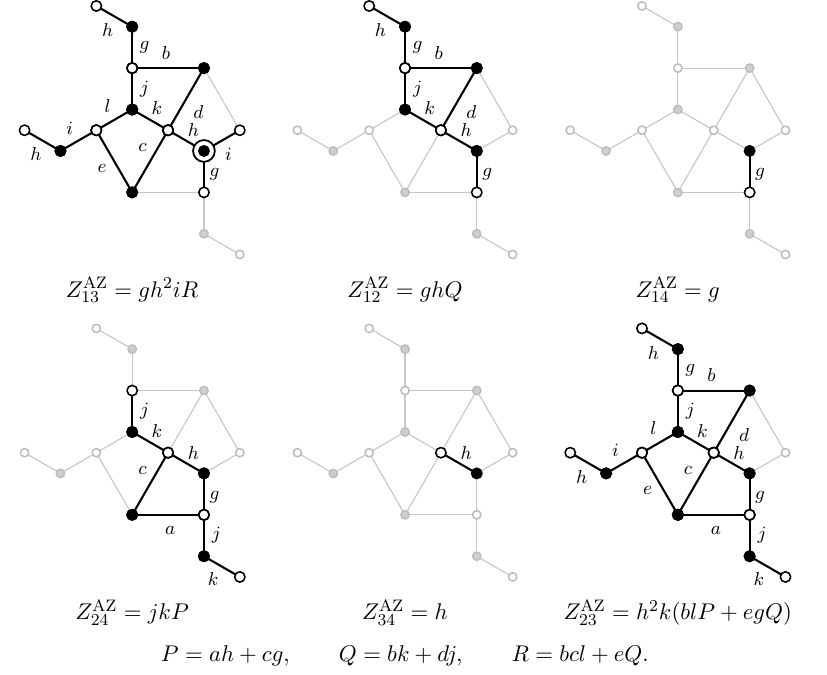}
\caption{Six $\mathrm{dP}_3$ support graphs appearing in the bilinear identity.}
\label{fig:dp3-bilinear}
\end{figure}

\begin{figure}[htbp]
  \centering
  \includegraphics[width=.95\linewidth]{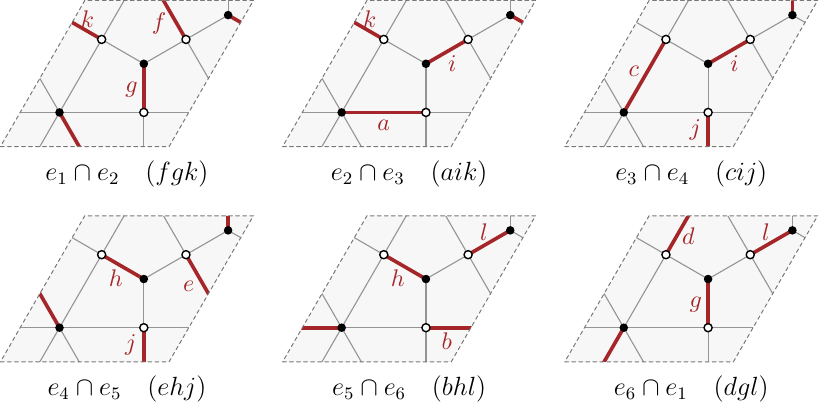}
  \caption{The six extremal perfect matchings of the
    $\operatorname{dP}_3$ torus graph, in cyclic order around the Newton
    polygon. Each panel shows the matching edges in red, with the
    corresponding vertex and matching weight below. }
  \label{fig:dp3-extremal-matchings}
\end{figure}

Take $c=(0,0,0,0,-1,1)$, choose the sides $e_2,e_3,e_4,e_5$ in cyclic
order, and use the periodic weights of \cref{fig:dp3-fundamental-newton}.
The six partition functions are shown in \cref{fig:dp3-bilinear}, where $\widetilde\graph^\AZ_{13}$ is the graph of \cref{fig:dp3-dimension-two}.
For this choice of sides, \cref{fig:dp3-extremal-matchings} gives
$\wt(M_{12})=aik$, $\wt(M_{34})=ehj$, and $\wt(M_{23})=cij$.
Since $e_2$ and $e_5$ are disjoint, $\wt(M_{14})=1$.

The bilinear identity becomes
\[
 Z_{13}^\AZ Z_{24}^\AZ
 = (aik)(ehj)\,Z_{12}^\AZ Z_{34}^\AZ
   +(cij)\,Z_{14}^\AZ Z_{23}^\AZ.
\]
Canceling the common monomial $gh^2ijk$ gives
\[
 PR=aehQ+c(blP+egQ).
\]

\subsection{Relationship with the octahedron recurrence}\label{sec:oct-rec}

\begin{figure}
\noindent\includegraphics[width=\linewidth]{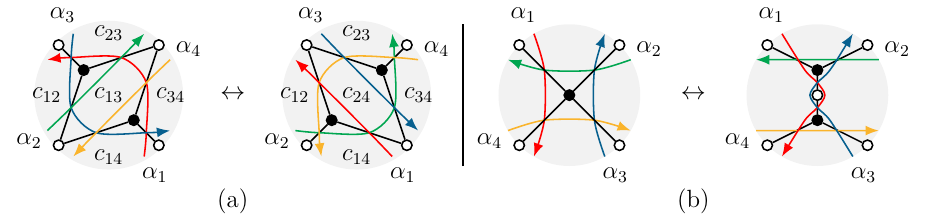}
\caption{
(a) The spider move along with the $c_{ij}$'s associated to the six faces and
(b) the contraction-uncontraction move.
}
\label{fig:moves_zigzags}
\end{figure}

Planar bipartite graphs have two local transformations called the
the \emph{spider move} and the \emph{contraction-uncontraction move} shown in \cref{fig:moves_zigzags}. We say that $\widetilde \graph$ and $\widetilde \graph'$ are \emph{move-equivalent} if there is a sequence of local moves that takes $\widetilde \graph$ to $\widetilde \graph'$. Here, we do not assume that the sequence is periodic.

Let $\widetilde \graph'$ be a graph that is move-equivalent to $\widetilde \graph$. We extend the definition of $\dabel$ and $\dabel^\circ$ to $\widetilde \graph'$ by the same local rule with the normalization that it agrees with the side-valued Abel map on $\widetilde \graph$ outside the finite region where the two graphs differ. 

The main result of George--Inchiostro~\cite{GeorgeInchiostro} applied to a sufficiently large cover of $\graph$ implies that, for any $c \in \ZZ^{E(N)}_0$, there is a move-equivalent graph that has a face $\widetilde \f$ satisfying
\[
\dabel(\widetilde\f) = c.
\]
Thus we may equivalently assign AZ partition functions to faces of graphs that are move-equivalent to $\widetilde \graph$. Moreover, the six faces that appear in a spider move have $c$'s of the form $c_{ij}$ appearing in the bilinear identity; see \cref{fig:moves_zigzags}(left). Therefore the combinatorial bilinear identity generalizes Speyer's theorem~\cite{Speyer_oct} that solutions to the weighted octahedron recurrence are partition functions for domino tilings of Aztec diamonds.

\subsection{A local generalization of Stanley's formula}\label{sec:AZ-local-moves}

\begin{figure}
\noindent\includegraphics[width=\linewidth]{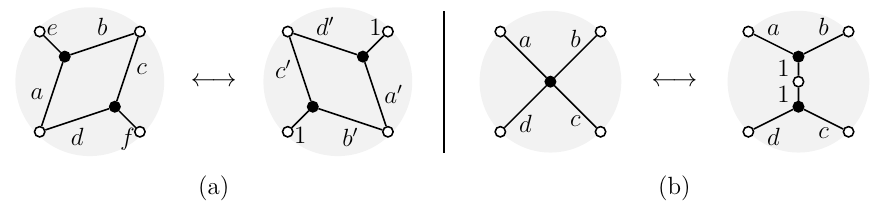}
\caption{
	Transformation of edge weights under
	(a) the spider move and
	(b) the contraction-uncontraction move.
	}
	\label{fig:moves_weights}
\end{figure}

In \cref{thm:bilinear_combinatorial}, we kept the graph $\widetilde \graph$ fixed and compared different AZ partition functions as we changed $c$. Instead, we may keep $c$ fixed and apply local moves to $\graph$, equivalently periodic local moves to $\widetilde \graph$. Each move induces a map on edge weights. For the spider move, the new edge weights in Figure~\ref{fig:moves_weights} after the move are given by 
\[
a'=\frac{af}{ac+bd},
\qquad
b'=\frac{bf}{ac+bd},
\qquad
c'=\frac{ce}{ac+bd},
\qquad
d'=\frac{de}{ac+bd},
\]
whereas for the contraction-uncontraction move, the new edge weights are as shown in Figure~\ref{fig:moves_weights}.

\begin{figure}
\noindent\includegraphics{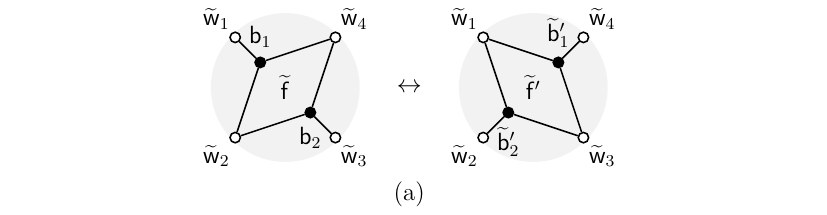}
\caption{
Labeling of vertices and faces in the spider move.
}
\label{fig:moves_vertices_faces_spider}
\end{figure}

Suppose the vertices and faces of the two sides of a spider move are labeled as in \cref{fig:moves_vertices_faces_spider}. Then from
\begin{align*}
\dabel^\circ(\widetilde\bl_1)
&=
\dabel^\circ(\widetilde\bl_2)
=\dabel^\circ(\widetilde\bl_1')
=
\dabel^\circ(\widetilde\bl_2')=
\dabel(\widetilde\f)-\delta_{\side(\alpha_1)}-\delta_{\side(\alpha_3)},
\end{align*}
we get that
\[
\Delta(\widetilde\bl_1) = \Delta(\widetilde\bl_2) = \Delta(\widetilde\bl_1') = \Delta(\widetilde\bl_2').
\]
Let $r$ denote the common dimension of $V(\widetilde\bl)$ for $\widetilde\bl = \widetilde \bl_1, \widetilde \bl_2,\widetilde \bl_3,\widetilde \bl_4$. After modifying the Kasteleyn sign by a gauge transformation, the AZ Kasteleyn matrices of the two graphs on either side of the spider move contain $r$ blocks of 
\[
\kast_{\mathrm{left}}
=
\begin{bmatrix}
e & 0\\
a & d\\
0 & f\\
b & -c
\end{bmatrix},
\qquad
\kast_{\mathrm{right}}
=
\begin{bmatrix}
d' & c'\\
0 & 1\\
-a' & b'\\
1 & 0
\end{bmatrix},
\]
respectively, where
\[
\kast_{\mathrm{left}}
=
\kast_{\mathrm{right}}
\begin{bmatrix}
b & -c\\
a & d
\end{bmatrix}.
\]
Index the lifts of the spider by $m\in\ZZ^2$. At the $m$-th lift,
the four black vertices
$\widetilde\bl_{1,m},\widetilde\bl_{2,m},
 \widetilde\bl'_{1,m},\widetilde\bl'_{2,m}$
have the same $\Delta$, so their associated spaces are canonically
identified. Write $r_m:=\dim V(\widetilde\bl_{1,m})$.
By the block identity above, the two black column blocks of
$\kast^\AZ_{\mathrm{left}}$ at this lift are obtained from the
corresponding blocks of $\kast^\AZ_{\mathrm{right}}$ by right
multiplication by
\[
\begin{bmatrix} b & -c \\ a & d \end{bmatrix}\otimes I_{r_m}.
\]
This contributes a factor of $(ac+bd)^{r_m}$ to the determinant.
The periodic spider move acts on all lifts, and thus, we obtain
\[
Z^\AZ_{\mathrm{left}}=(ac+bd)^{\sum_{m\in\ZZ^2} r_m}Z^\AZ_{\mathrm{right}}.
\]
This is a direct generalization of Stanley's formula; cf. the end of Section~\ref{Sec:eg:square}.

\begin{figure}
\noindent\includegraphics{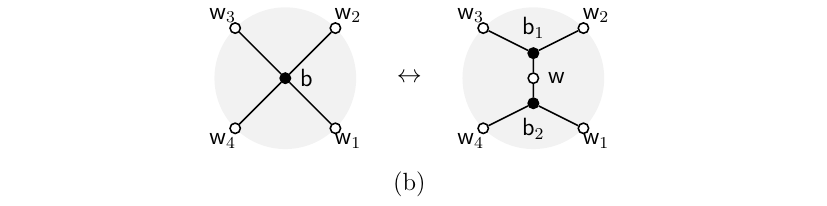}
\caption{
Labeling of vertices and faces in the contraction-uncontraction move.
}
\label{fig:moves_vertices_faces_cunc}
\end{figure}

\section{Toric geometry}

\subsection{The Kasteleyn matrix}

For $m=(i,j)\in\ZZ^2$ and $(z,w)\in\algebraictorus$, let
\[
\chi^m(z,w):=z^iw^j
\]
be the corresponding \emph{character}. Given a vertex $\vert \in V(\graph)$, we denote by $\widetilde\vert_0$ its lift in $R$. Any other lift if of the form $\widetilde\vert_m:=\widetilde\vert_0+m$ for some $m \in \ZZ^2$.

The \emph{Kasteleyn matrix} is the morphism of trivial vector
bundles on $\algebraictorus$
\begin{equation}\label{eq:kast_torus}
\kast:
\bigoplus_{\bl\in B(\graph)}
\mathcal O_{\algebraictorus}
\rightarrow
\bigoplus_{\wh\in W(\graph)}
\mathcal O_{\algebraictorus},
\qquad
\kast_{\wh\bl}(z,w)
:=\sum_{{
\e=\bl\wh}}
\wt(\e)\kappa(\e)\chi^{\llbracket  \e \rrbracket}(z,w),
\end{equation}
where 
\[
\llbracket  \e \rrbracket:=(\e\wedge\gamma_w,-\e\wedge\gamma_z)
\]
and $\wedge$ denotes the signed intersection number. The determinant
\[
\mathsf P(z,w):=\det  \kast(z,w) 
\]
is called the \emph{characteristic polynomial}.

\begin{theorem}[Kasteleyn~{\cite{Kas63}}]
Up to a constant times a character,
    \[
     \mathsf P(z,w) = \sum_{\text{dimer covers}~M} \pm \wt(M) \chi^{[M-M_0]}(z,w),
    \]
    where $\pm$ denotes a sign that only depends on the homology class $[M-M_0] \in \ZZ^2$.
\end{theorem}

\subsection{Toric surfaces and the spectral curve}

The Newton polygon $N$ determines a toric surface $\ts$
compactifying $\algebraictorus$ such that the action of $(\CC^\times)^2$ on itself by multiplication extends to $\ts$; see \cite{FultonToric,CLSToric} for details. The surface $\ts$ is covered by affine charts which can be described in terms of the vertices and edges of $N$. For each edge $\side\in E(N)$, the corresponding affine chart is
\[
U_\side:=
\operatorname{Spec}
\CC\left[
\chi^m:
m\in\ZZ^2,
\langle m,\side^\perp\rangle\geq 0
\right].
\]
Similarly, for each vertex $v\in V(N)$ with incident edges $\side_1,\side_2$, let
\[
U_v:=
\operatorname{Spec}
\CC\left[
\chi^m:
m\in\ZZ^2,\ 
\langle m,\side_i^\perp\rangle\geq 0
\text{ for }i=1,2
\right].
\]
We also write 
\[
U_0:=\operatorname{Spec}\CC[\chi^m:m\in\ZZ^2]=\algebraictorus
\] 
for the dense torus. \cref{ass:Newton-polygon} implies that
\[
U_v\cong\CC^2,\qquad
U_\side\cong\CC\times\CC^\times.
\]
More precisely, after an $\operatorname{SL}_2(\ZZ)$ transformation and a translation, we may assume that
\[
v=(0,0),\qquad \side_1 = (0,1) \to (0,0), \qquad \side_2=(0,0) \to (1,0).
\]
Then $U_0=\operatorname{Spec} \CC[z^{\pm 1},w^{\pm 1}]$ and
\begin{equation}\label{eq:toric_charts}
U_v=\operatorname{Spec}\CC[z,w],\qquad
U_{\side_1}=\operatorname{Spec}\CC[z,w^{\pm1}],
\qquad
U_{\side_2}=\operatorname{Spec}\CC[z^{\pm1},w].
\end{equation}

The boundary of $\ts$ decomposes into irreducible components
\[
\ts\setminus\algebraictorus
=\bigcup_{\side\in E(N)}D_\side, \qquad \text{where }D_\side \cong \CC\mathbb P^1,
\]
where, in the charts~\eqref{eq:toric_charts}, the toric divisors $D_{\side_1}$ and $D_{\side_2}$
are locally given by $z=0$ and $w=0$ respectively,
and intersect at the torus fixed point
$p_v:=\{z=w=0\}$.

The closure of the vanishing locus
\begin{equation}\label{eq:curve_P}
\curve:=\overline{\{(z,w) \in (\CC^\times)^2:\mathsf P(z,w)=0\}} \subset \ts.
\end{equation}
is called the \emph{spectral curve}. It is a curve of (arithmetic) genus $g:=|N^\circ \cap \ZZ^2|$. 

Let $\curve_\infty:= \curve \cap (\ts \setminus(\CC^\times)^2)$. $\curve_\infty$ contains one point in each $D_\side$ which we denote by $\nu_\side$ and call the \emph{point at infinity} corresponding to $\side$.

By \cite[Theorem~5.1]{KOS06}, the spectral curve is a special
type of real algebraic curve called a \emph{simple Harnack curve}.
Its real locus consists of $g+1$ topological circles called
\emph{ovals}. There is a distinguished oval $O_0$ called the
\emph{outer oval} which contains all the points at infinity.
The Harnack property implies that the cyclic order of the points at infinity around $O_0$
coincides with that of the corresponding sides around $N$~\cite{Mik00}.
The remaining ovals are called \emph{compact ovals}.

\subsection{Cohomology of toric line bundles}

We recall the combinatorial description of cohomology of line bundles
on toric surfaces; see \cite[Section~9.1]{CLSToric}. Every line bundle on $\ts$ is of the form
\[
\mathcal L_c:=\mathcal O_\ts(D_c), \qquad D_c = \sum_{\side \in E(N)} c_\side D_\side,
\]
for some $c \in \ZZ^{E(N)}$. By definition, this means that for an open $U \subseteq \ts$,
\[
\Gamma(U,\mathcal L_c):=\{ f \in \CC(\ts)^\times: (\operatorname{div} f+D_c)|_U \geq 0\} \cup \{0\}.
\]
Since $D_c$ is supported on the boundary of $\ts$, $f$ is regular on $U_0$, \emph{i.e.} $f \in \CC[\chi^m: m \in \ZZ^2]$.

\begin{lemma}
For a character $\chi^m$, $m \in \ZZ^2$, 
\[
\operatorname{div} \chi^m = \sum_{\side \in E(N)} \langle m,\side^\perp \rangle D_\side.
\]
\end{lemma}
\begin{proof}
We can compute the order of vanishing of $\chi^m$ along $D_\side$ in the chart $U_\side$ with $\side=\side_2$ in~\eqref{eq:toric_charts}. Suppose $\chi^m(z,w) = z^i w^j$. Since $\side^\perp = (0,1)$, we get that the order of vanishing is $j = \langle (i,j), (0,1)\rangle$.
\end{proof}

Thus, for $U = U_v,U_\side,U_0$, we have the weight decomposition
\[\Gamma(U,\mathcal L_c) = \bigoplus_{m \in \ZZ^2} \Gamma(U,\mathcal L_c)_m,\] where
\begin{align*}
\Gamma(U_v,\mathcal L_c)_m
&=
\begin{cases}
\CC\cdot\chi^m,
&\text{if }
\langle m,\side^\perp\rangle+c_\side\geq0
\text{ for both }\side\ni v,\\
0,&\text{otherwise},
\end{cases}\\
\Gamma(U_\side,\mathcal L_c)_m
&=
\begin{cases}
\CC\cdot\chi^m,
&\text{if }
\langle m,\side^\perp\rangle+c_\side\geq0,\\
0,&\text{otherwise},
\end{cases}\\
\Gamma(U_0,\mathcal L_c)_m
&=\CC\cdot\chi^m.
\end{align*}

We define the $+$-subgraph of $\mathcal{L}_c$ in exactly the same way as the $+$-subgraph of a vertex of
$\graph$. For $m\in\ZZ^2$, define the
\emph{cyclic sign sequence}
$
\sign_m(\mathcal L_c)
:=(\sign_{\side,m}(\mathcal L_c))_{\side\in E(N)}$ by
\[
\sign_{\side,m}(\mathcal L_c)
:=
\begin{cases}
+,&\langle m,\side^\perp\rangle+{c_\side}\geq0,\\
-,&\langle m,\side^\perp\rangle+{c_\side}<0.
\end{cases}
\]
The \emph{$+$-subgraph}
$
\Delta_m(\mathcal L_c)\subseteq C_N
$
is the induced subgraph on those vertices $\side\in E(N)$ for
which $\sign_{\side,m}(\mathcal L_c)=+$.

Consider the \emph{augmented cellular chain complex}
\begin{equation}\label{eq:plus-chain-complex}
\widetilde C_\bullet(\Delta_m(\mathcal L_c))
:=
\left[
\widetilde C_1(\Delta_m(\mathcal L_c))
\xrightarrow{\partial}
\widetilde C_0(\Delta_m(\mathcal L_c))
\xrightarrow{\operatorname{aug}}
\widetilde C_{-1}(\Delta_m(\mathcal L_c))
\right],
\end{equation}
where
\[
\begin{aligned}
\widetilde C_{-1}(\Delta_m(\mathcal L_c))&:=\CC^{\{\varnothing\}}, \\
\widetilde C_0(\Delta_m(\mathcal L_c))&:=\CC^{V(\Delta_m(\mathcal L_c))}, \\
\widetilde C_1(\Delta_m(\mathcal L_c))&:=\CC^{E(\Delta_m(\mathcal L_c))},
\end{aligned}
\]
and the \emph{boundary map} $\partial$ and \emph{augmentation map} $\operatorname{aug}$ are respectively defined by
\[
\partial[\side_-,\side_+]:=\side_+-\side_-, \qquad \operatorname{aug}\left(\sum_{\side} a_\side \side\right):=\left(\sum_\side a_\side\right) \varnothing,
\]
where $[\side_-,\side_+]$ denotes the edge of $C_N$ between two vertices $\side_-,\side_+$ that are consecutive in counterclockwise cyclic order around $N$ and $\varnothing$ denotes the empty cell. For $i = -1,0,1$, the \emph{reduced homology group} is defined as
\[
\widetilde H_i(\Delta_m(\mathcal L_c)):=H_i(\widetilde C_\bullet(\Delta_m(\mathcal L_c))).
\]

The \emph{toric \v Cech complex} is
\[
\check C^\bullet(\mathcal L_c)=\bigoplus_{m \in \ZZ^2}\check C^\bullet(\mathcal L_c)_m,
\]
where
\begin{equation}\label{eq:toric-cech-weight}
\check C^\bullet(\mathcal L_c)_m:=
\left[
\bigoplus_{v\in V(N)}\Gamma(U_v,\mathcal L_c)_m
\xrightarrow{d^0}
\bigoplus_{\side\in E(N)}\Gamma(U_\side,\mathcal L_c)_m
\xrightarrow{d^1}
\Gamma(U_0,\mathcal L_c)_m
\right],
\end{equation}
with the terms in degree $0,1,2$. The differentials $d^0$ and $d^1$ are signed
restriction maps. Identifying
vertices of $N$ with edges of $C_N$ and edges
of $N$ with vertices of $C_N$ respectively, we obtain an isomorphism
\begin{equation}\label{eq:cech_cellular_isom}
\check C^\bullet(\mathcal L_c)_m
\cong
\left[
\CC^{E(\Delta_m(\mathcal L_c))}
\xrightarrow{\partial}
\CC^{V(\Delta_m(\mathcal L_c))}
\xrightarrow{\operatorname{aug}}
\CC
\right]
=
\widetilde C_{1-\bullet}(\Delta_m(\mathcal L_c)).
\end{equation}

Taking cohomology, we obtain
\begin{equation}\label{eq:toric-cohomology-signs}
H^\bullet(\mathcal L_c)
=\bigoplus_{m\in\ZZ^2}H^\bullet(\mathcal L_c)_m,
\qquad
H^\bullet(\mathcal L_c)_m
\cong\widetilde H_{1-\bullet}(\Delta_m(\mathcal L_c)).
\end{equation}

Moreover, this description of cohomology is compatible with morphisms of line bundles. Precisely, suppose a character $\chi^u,u\in\ZZ^2$, defines a morphism of line bundles 
\[
\chi^u:\mathcal L_c\to\mathcal L_{c'}.
\] 
This means that
\[
\chi^u \in H^0(\mathcal Hom(\mathcal L_c,\mathcal L_{c'})) = H^0(\mathcal L_{c'-c}).
\]
From the toric \v Cech complex, we get
\[
\langle u,\side^\perp\rangle+c'_\side-c_\side \geq 0,\qquad \text{for all $\side \in E(N)$,}
\]
which implies that for all $m \in \ZZ^2$, we have an inclusion
\begin{equation}\label{eq:toric-plus-inclusion}
\Delta_m(\mathcal L_c)
\subseteq\Delta_{m+u}(\mathcal L_{c'}),
\end{equation}
and under the identifications~\eqref{eq:cech_cellular_isom},
the induced map
\[
\check C^\bullet(\mathcal L_c)_m\rightarrow
\check C^\bullet(\mathcal L_{c'})_{m+u}
\]
is the map on augmented cellular chain complexes induced by the inclusion~\eqref{eq:toric-plus-inclusion}, \emph{i.e.} the following diagram commutes
\[
\begin{tikzcd}
\check C^\bullet(\mathcal L_c)_m
\arrow[r]
\arrow[d, "\cong"']
&
\check C^\bullet(\mathcal L_{c'})_{m+u}
\arrow[d, "\cong"]
\\
\widetilde C_{1-\bullet}(\Delta_m(\mathcal L_c))
\arrow[r]
&
\widetilde C_{1-\bullet}(\Delta_{m+u}(\mathcal L_{c'}))
\end{tikzcd}.
\]
Taking cohomology, we obtain that
\[
\begin{tikzcd}
\check H^\bullet(\mathcal L_c)_m
\arrow[r]
\arrow[d, "\cong"']
&
\check H^\bullet(\mathcal L_{c'})_{m+u}
\arrow[d, "\cong"]
\\
\widetilde H_{1-\bullet}(\Delta_m(\mathcal L_c))
\arrow[r]
&
\widetilde H_{1-\bullet}(\Delta_{m+u}(\mathcal L_{c'}))
\end{tikzcd}
\]
commutes.

\section{The \texorpdfstring{$\tau$}{τ}-function}

\subsection{The Kasteleyn morphism}

Fix $c \in \ZZ^{E(N)}_0$. Recall that for a vertex ${\vert}\in V(\graph)$, we denote by $\widetilde\vert_0$ its lift in the fundamental rectangle $R$. Let
\begin{equation}\label{eq:vertex-bundles}
\mathcal L_{{\vert}}
:=\mathcal L_{\dabel^\circ(\widetilde{\vert}_0)-c}, \qquad 
\mathcal E
:=\bigoplus_{\bl\in B(\graph)}\mathcal L_{{\bl}},
\qquad
\mathcal F
:=\bigoplus_{\wh\in W(\graph)}\mathcal L_{\wh}.
\end{equation}

\begin{proposition}[George--Goncharov--Kenyon~{\cite[Proposition~5.1]{GGK22}}]
\label{prop:extended-kasteleyn}

The Kasteleyn matrix~\eqref{eq:kast_torus} defines a
morphism 
\begin{equation}\label{eq:kast}
\kast:\mathcal E \rightarrow \mathcal F
\end{equation}
of vector bundles on $\ts$.
\end{proposition}

The morphism $\kast$ sits inside a short exact sequence of sheaves
\begin{equation}\label{eq:SES}
0 \to \mathcal E \xrightarrow{\kast} \mathcal F \to i_*\mathscr L \to 0,
\end{equation}
where $\mathscr L$ is a line bundle of degree $g-1$ on $\curve$
and $i:\curve \hookrightarrow \ts$ is the embedding;
see \cite[Section~6 and Proposition~6.4]{GGK22}. 

\begin{remark}
If the spectral curve is singular, we work throughout with its normalization, still denoted by $\curve$. In this case, we replace $g$ by the genus of the normalization, and $i:\curve\to\ts$ by the composition of the normalization map with the inclusion of the
spectral curve in $\ts$.
\end{remark}

\subsection{The \texorpdfstring{$\tau$}{τ}-function}

Composing $\dabel$ with the map sending $\side$ to $\nu_\side$, we obtain a map
\[
\bm d: V(\widetilde \graph) \to \ZZ^{\curve_\infty} 
\]
called the \emph{discrete Abel map}, where we identify the right-hand side with divisors on $\curve$ supported on $\curve_\infty$.

\begin{lemma}\label{lem:Mscr_acyclic}
The line bundle $\mathscr L$ is acyclic, \emph{i.e.}
$
H^\bullet(\mathscr L)=0.
$
\end{lemma}
\begin{proof}
A \emph{standard divisor} is an effective
divisor consisting of exactly one point on each of the $g$ compact
ovals of $\curve$. For any white vertex $\wh$, we have
\[
\mathscr L\cong\mathcal O_\curve(S_{\wh}+\bm d(\wh)-\sum_{\side \in E(N)} c_\side \nu_\side),
\]
where $S_{\wh}$ is a standard divisor; see~\cite[Theorem~1]{KO06} and \cite[Propositions 36 and 47]{BCT22}.

Since $S_{\wh}+\bm d(\wh)$ is a real divisor, $\mathscr L$
is defined over $\RR$. By~\cite[Tag 02KH]{stacks-project},
\[
H^0(\curve(\RR),\mathscr L(\RR))\otimes_\RR\CC
\cong H^0(\curve,\mathscr L).
\]
Thus, if $H^0(\mathscr L)\neq0$, there is a nonzero real section
$f\in H^0(\curve(\RR),\mathscr L(\RR))$, which we regard as
a real meromorphic function, satisfying
\[
E:=\operatorname{div}(f)+S_{\wh}+\bm d(\wh)
-\sum_{\side\in E(N)}c_\side\nu_\side\ge0.
\]
On each compact oval $O$, 
\[
\operatorname{div} f|_O + S_\wh|_O \geq0.
\]
If $f$ has a pole at $S_\wh|_O$, it changes sign across it and
therefore $f$ must have a zero somewhere else on $O$. If it has no pole, the
point of $S_{\wh}|_O$ is in $E$. Thus
\[\deg E|_O \geq 1
\]
for each of the $g$ compact ovals $O$, contradicting
$\deg E=g-1$.

Hence $H^0(\mathscr L)=0$ and therefore
$H^1(\mathscr L)=0$ by the Riemann--Roch theorem.
\end{proof}

\begin{definition}
The \emph{$\tau$-function} associated with $c \in \ZZ^{E(N)}_0$ is the canonical element
\[
\tau:=1\in \det H^\bullet(\mathscr L)^{-1}=(\CC,0).
\]
\end{definition}

\subsection{The \texorpdfstring{$\tau$}{τ}-function and the AZ partition function}\label{sec:tau-and-AZ}

Recall that for $\vert\in V(\graph)$ and $m\in\ZZ^2$, we denote by
$\widetilde\vert_m=\widetilde\vert_0+m$ the corresponding lift of
$\vert$ to $\widetilde\graph$. The modified side-valued Abel map
has the following quasi-periodicity:
\begin{equation}\label{eq:abel-quasiperiodicity}
\dabel^\circ(\widetilde\vert_m)_\side
=
\dabel^\circ(\widetilde\vert_0)_\side
+\langle m,\side^\perp\rangle,
\qquad \side\in E(N);
\end{equation}
see for example \cite[Section~3]{Foc15}.

\begin{lemma}\label{lem:toric-combinatorial-plus}
For every $\vert\in V(\graph)$ and $m\in\ZZ^2$, we have
\[
\Delta_m(\mathcal L_\vert)
=
\Delta(\widetilde\vert_m).
\]
\end{lemma}
\begin{proof}
By the definition of $\mathcal L_\vert$, a side $\side\in E(N)$
is a vertex of $\Delta_m(\mathcal L_\vert)$ if and only if
\[
\langle m,\side^\perp\rangle
+\dabel^\circ(\widetilde\vert_0)_\side-c_\side
\geq 0.
\]
By~\eqref{eq:abel-quasiperiodicity}, this is equivalent to
\[
\dabel^\circ(\widetilde\vert_m)_\side\geq c_\side,
\]
which is precisely the sign condition defining
$\Delta(\widetilde\vert_m)$.
\end{proof}

Thus
\begin{align*}
\check C^\bullet(\mathcal E)&=\bigoplus_{\bl \in B(\graph)}\bigoplus_{m \in \ZZ^2} \check C^\bullet(\mathcal L_\bl)_m\\
&\cong \bigoplus_{\bl \in B(\graph)}\bigoplus_{m \in \ZZ^2} \widetilde C_{1-\bullet}(\Delta_m(\mathcal L_\bl))=\bigoplus_{\widetilde \bl \in B(\widetilde \graph)}\widetilde C_{1-\bullet}(\Delta(\widetilde \bl)),\\
\check C^\bullet(\mathcal F)&=\bigoplus_{\wh \in W(\graph)}\bigoplus_{m \in \ZZ^2} \check C^\bullet(\mathcal L_\wh)_m\\
&\cong \bigoplus_{\wh \in W(\graph)}\bigoplus_{m \in \ZZ^2} \widetilde C_{1-\bullet}(\Delta_m(\mathcal L_\wh))=\bigoplus_{\widetilde \wh \in W(\widetilde \graph)}\widetilde C_{1-\bullet}(\Delta(\widetilde \wh)).
\end{align*}

By \eqref{eq:toric-cohomology-signs}, we obtain
\begin{equation}\label{eq:AZ-cohomology-spaces}
H^1(\mathcal E)
\cong
\bigoplus_{\widetilde\bl\in B(\widetilde\graph)}
V(\widetilde\bl),\qquad
H^1(\mathcal F)
\cong
\bigoplus_{\widetilde\wh\in W(\widetilde\graph)}
V(\widetilde\wh).
\end{equation}

\begin{lemma}
Under the isomorphisms~\eqref{eq:AZ-cohomology-spaces}, the morphism
\begin{equation}\label{eq:kast-H1-AZ}
H^1(\kast):H^1(\mathcal E)\rightarrow H^1(\mathcal F)
\end{equation}
coincides with the AZ Kasteleyn matrix $\kast^\AZ$
defined in~\eqref{eq:AZ-kasteleyn-combinatorial}.
\end{lemma}
\begin{proof}
Let $\e=\bl\wh\in E(\graph)$ and $m\in\ZZ^2$. The term
$\wt(\e)\kappa(\e)\chi^{\llbracket\e\rrbracket}$ of the
Kasteleyn morphism induces a map
\[
H^1(\mathcal L_\bl)_m
\rightarrow
H^1(\mathcal L_\wh)_{m+\llbracket\e\rrbracket}.
\]
Let $\widetilde\e$ be the lift of $\e$ joining
$\widetilde\bl_m$ to
$\widetilde\wh_{m+\llbracket\e\rrbracket}$.
By~\eqref{eq:toric-plus-inclusion} and
\cref{lem:toric-combinatorial-plus}, the induced map is identified with
\[
\wt(\e)\kappa(\e)(\phi_{\widetilde\e})_*:
V(\widetilde\bl_m)
\rightarrow
V(\widetilde\wh_{m+\llbracket\e\rrbracket}).
\]
Summing over all edges and all $m\in\ZZ^2$ completes the proof.
\end{proof}

\begin{corollary}
    $\kast^\AZ$ is a finite matrix.
\end{corollary}
\begin{proof}
The cohomology groups of line bundles on projective varietes are finite dimensional; see for example \cite[Theorem~III.5.2]{hartshorne}.
\end{proof}

\begin{lemma}\label{lem:vanishing}
For every $\vert\in V(\graph)$, we have
\[
H^0(\mathcal L_\vert)=H^2(\mathcal L_\vert)=0.
\]
In particular,
\[
H^0(\mathcal E)=H^2(\mathcal E)=0,
\qquad
H^0(\mathcal F)=H^2(\mathcal F)=0.
\]
\end{lemma}

\begin{proof}
Fix $\vert\in V(\graph)$ and $m\in\ZZ^2$. By \eqref{eq:toric-cohomology-signs}, we need to show that
\[
\widetilde H_1(\Delta_m(\mathcal L_\vert))
=
\widetilde H_{-1}(\Delta_m(\mathcal L_\vert))=0,
\]
\emph{i.e.} that $\Delta_m(\mathcal L_\vert) \neq \varnothing, C_N$. By \cref{lem:toric-combinatorial-plus}, this is equivalent to showing that
$
\sign(\widetilde \vert_m) 
$
is neither all $+$ nor all $-$.

\begin{enumerate}
    \item $\vert = \wh$ is a white vertex: We have
    \[
    \deg (\dabel^\circ(\widetilde \vert_m)-c)=-1.
    \]
    Thus the signs cannot be all $+$. If they were all $-$, then 
    \[
    \dabel^\circ(\widetilde \vert_m)_\side-c_\side \leq -1
    \]
    for every $\side \in E(N)$, so that 
    \[
    -1 = \deg (\dabel^\circ(\widetilde \vert_m)-c) \leq -|E(N)| \leq -3,
    \]
    a contradiction.
    \item $\vert = \bl$ is a black vertex: We have 
     \[
    \deg (\dabel^\circ(\widetilde \vert_m)-c)=1-\deg(\bl).
    \]
    By minimality of $\graph$,
    \[
    2 \leq \deg(\bl) \leq |E(N)|,
    \]
    so that 
    \[
    1-|E(N)| \leq \deg (\dabel^\circ(\widetilde \vert_m)-c) \leq -1.
    \]
    Thus again the signs cannot all be $+$. If they were all $-$, we would have 
    \[
    \deg (\dabel^\circ(\widetilde \vert_m)-c) \leq -|E(N)|,
    \]
    a contradiction.
\end{enumerate}
\end{proof}

By \cref{lem:vanishing}, the long exact sequence in cohomology
of~\eqref{eq:SES} reduces to
\begin{equation} \label{eq:LES-kast-seq}
0\rightarrow H^0(\mathscr L)
\rightarrow H^1(\mathcal E)
\xrightarrow{H^1(\kast)}H^1(\mathcal F)
\rightarrow H^1(\mathscr L)\rightarrow0.
\end{equation}

\begin{corollary}
    The AZ Kasteleyn matrix $\kast^\AZ$ is a  square matrix.
\end{corollary}
\begin{proof}
By~\cref{lem:Mscr_acyclic}, $H^\bullet(\mathscr L)=0$ and therefore \eqref{eq:LES-kast-seq} shows that $H^1(\kast)$ is an isomorphism.
\end{proof}

\begin{lemma}\label{prop:tau-cohomological}
There is a canonical isomorphism 
\[
\det H^\bullet(\mathscr L)^{-1}
\cong
\det H^1(\mathcal E)^{-1}\otimes\det H^1(\mathcal F)
\]
obtained by applying~\cref{cor:complexes_det_isom} to the long exact sequence in cohomology \eqref{eq:LES-kast-seq} under which $\tau \mapsto \det H^1(\kast)$.
\end{lemma}

\begin{proof}
We apply \cref{lem:qis-det-coh} to the short exact sequence
\[
0 \to \check C^\bullet(\mathcal E) \to \check C^\bullet(\mathcal F) \to \check C^\bullet(i_* \mathscr L) \to 0
\]
of toric \v Cech complexes. Although these complexes generally have infinite-dimensional terms, the proof of \cref{lem:qis-det-coh} only uses their cohomology groups, which are finite dimensional. Alternatively, one can work with the finite-dimensional truncations constructed in \cref{sec:truncation}. 
\end{proof}


\section{The bilinear identity}

\subsection{The algebro-geometric bilinear identity}\label{sec:bilinear-identity-spectral-curve}

Let $c \in \ZZ_0^{E(N)}$ and let $\alpha_1,\alpha_2,\alpha_3,\alpha_4 \in \zz$ be four zig-zag paths such that the corresponding edges of $N$ appear in counterclockwise cyclic order. For $i<j$, let
\[
c_{ij}:=c+\delta_{\side(\alpha_i)}+\delta_{\side(\alpha_j)}-\delta_{\side(\alpha_1)}-\delta_{\side(\alpha_3)},
\]
Let $\nu_i:=\nu_{\side(\alpha_i)}$. 

We specify the dependence on $c$ by writing
$\mathcal E_c$, $\mathcal F_c$ and $\mathscr L_c$ for the sheaves
in~\eqref{eq:SES}. Let
\begin{equation}\label{eq:spectral-N}
 \mathscr M:=\mathscr L_c(\nu_1+\nu_3),
 \qquad \mathscr L_{ij}:=\mathscr L_{c_{ij}}=\mathscr M(-\nu_i-\nu_j).
\end{equation}

Consider the short exact sequence
\begin{equation}\label{eq:curve-evaluation-sequence}
 0\rightarrow\mathscr L_{ij}\rightarrow\mathscr M
 \xrightarrow{(\operatorname{ev}_i,\operatorname{ev}_j)}
 \mathscr M|_{\nu_i}\oplus\mathscr M|_{\nu_j}\rightarrow0,
\end{equation}
where $\operatorname{ev}_i:\mathscr M \to \mathscr M|_{\nu_i}$ denotes the evaluation map. Using~\cref{lem:Mscr_acyclic}, the corresponding long exact sequence in cohomology is
\begin{equation}\label{eq:LES:LM}
0 \to H^0(\mathscr M) \to \mathscr M|_{\nu_i}\oplus\mathscr M|_{\nu_j} \to 0 \to H^1(\mathscr M) \to 0,
\end{equation}
which shows that $H^1(\mathscr M)=0$ and that
\[
 (\operatorname{ev}_i,\operatorname{ev}_j):H^0(\mathscr M)
\to \mathscr M|_{\nu_i}\oplus\mathscr M|_{\nu_j}
\]
is an isomorphism. In particular, $\dim H^0(\mathscr M)=2$.

For $i<j$, define the determinant
\[
 \Delta_{ij}:=\det(\operatorname{ev}_i,\operatorname{ev}_j)
 \in \det H^0(\mathscr M)^{-1}\otimes
 \mathscr M|_{\nu_i}\otimes\mathscr M|_{\nu_j}.
\]
Let $\tau_{ij}$ denote the $\tau$-function associated to $c_{ij}$, \emph{i.e.} the canonical element of $\det H^\bullet(\mathscr L_{ij})^{-1}$.
Taking determinants in \eqref{eq:LES:LM}
gives a canonical isomorphism
\begin{equation}\label{eq:det-isom-mij}
 \det H^\bullet(\mathscr L_{ij})^{-1}
 \cong \det H^0(\mathscr M)^{-1}\otimes
 \mathscr M|_{\nu_i}\otimes\mathscr M|_{\nu_j},
\end{equation}
under which $\tau_{ij}\mapsto\Delta_{ij}$ similarly to \cref{prop:tau-cohomological}.

\begin{theorem}[Algebro-geometric bilinear identity]
\label{thm:bilinear-identity-curve}
Under the isomorphisms~\eqref{eq:det-isom-mij},
we have
\begin{equation}\label{eq:bilinear-identity}
 \Delta_{13}\otimes\Delta_{24}
 =\Delta_{12}\otimes\Delta_{34}
  +\Delta_{14}\otimes\Delta_{23}
\end{equation}
inside
\[
 \det H^0(\mathscr M)^{-2}\otimes
 \mathscr M|_{\nu_1}\otimes\mathscr M|_{\nu_2}
 \otimes\mathscr M|_{\nu_3}\otimes\mathscr M|_{\nu_4}.
\]
\end{theorem}

\begin{proof}
The identity~\eqref{eq:bilinear-identity} is just the Pl\"ucker relation for the point in the Grassmannian $\operatorname{Gr}(2,4)$ determined by the inclusion
\begin{equation}\label{eq:ev_map}
H^0(\mathscr M) \xrightarrow{(\operatorname{ev}_1,\operatorname{ev}_2,\operatorname{ev}_3,\operatorname{ev}_4)}\mathscr M|_{\nu_1}\oplus\mathscr M|_{\nu_2}
 \oplus\mathscr M|_{\nu_3}\oplus\mathscr M|_{\nu_4}.
\end{equation}
\end{proof}

\subsection{The bilinear identity as Fay's trisecant identity}\label{sec:bilinear-fay}

We use the conventions of~\cite[Section~2]{BCT22}.
Choose $a$-cycles on $\curve$ to be the compact ovals $A_1,\dots,A_g$. Choose dual cycles $B_1,\dots,B_g$
as in~\cite[Section~2.2]{BCT22}, obtaining a symplectic basis
of $H_1(\curve,\ZZ)$.
Let $\omega_1,\dots,\omega_g$ be the holomorphic differentials
normalized by
\[
\int_{A_i}\omega_j=\delta_{ij}.
\]
Define the \emph{period matrix} and \emph{Jacobian} by
\[
\Omega_{ij}:=\int_{B_i}\omega_j,
\qquad
\operatorname{Jac}(\curve):=
\CC^g/(\ZZ^g+\Omega\ZZ^g).
\]

Fix a basepoint $\zeta_0$ on the outer oval away from the points at infinity.
The \emph{Abel map} is
\[
\mu:\curve\to\operatorname{Jac}(\curve),
\qquad
\zeta\mapsto
\left(\int_{\zeta_0}^{\zeta}\omega_j\right)_{j=1}^g,
\]
and is extended additively to divisors.
The \emph{theta function} is
\[
\theta(z):=
\sum_{m\in\ZZ^g}
\exp (\pi\imunit \langle m,\Omega m \rangle
          +2\pi\imunit \langle m,z\rangle ).
\]

For a degree-zero divisor $D=\sum_{j=1}^n c_j\zeta_j$,
the \emph{$a$-normalized differential of the third kind}
$\omega_D$ is the unique meromorphic differential with
at most simple poles at the $p_j$, no other poles, zero $a$-periods and
\[
\operatorname{res}_{\zeta_j}\omega_D=c_j;
\]
see~\cite[Chapter I]{Fay73}.

Riemann's theorem, specialized to standard divisors~\cite[Section 2.4]{BCT22}, gives
\[
\operatorname{div}
\theta(\mu(\zeta)-\mu(S)+\Delta)=S
\]
where $S$ is a standard divisor and $\Delta\in\CC^g$ is
the \emph{vector of Riemann constants}. By the results of \cite{BCT22}, for $1 \leq i \leq 4$, there is a standard divisor $S_i$ such that the line bundle $\mathscr M \cong \mathcal O_\curve(S_i+\nu_i)$. Set
\[
\xi:=\Delta-\mu(S_1)-\mu(\nu_1),
\qquad
H_i(\zeta):=
\exp\left(\int_{\zeta_0}^{\zeta}\omega_{\nu_i-\nu_1}\right).
\]
For $1\leq i\leq4$, the expression
\[
f_i(\zeta):=
\frac{\theta(\xi+\mu(\zeta)+\mu(\nu_i))}
     {\theta(\xi+\mu(\zeta)+\mu(\nu_1))}
H_i(\zeta).
\]
defines a meromorphic function satisfying
\[
\operatorname{div}(f_i)=S_i-S_1+\nu_i-\nu_1.
\]
Here, the integrals in the exponential factors and the Abel-map integrals are taken along compatible paths \emph{i.e.} we fix a path from $\zeta_0$ to $\nu_i$ for each $i$ and use this fixed path in all integrals. We will choose specific paths in Section~\ref{sec:proof-bilinear-combinatorial}.

Choose local coordinates $t$ centered at $\nu_1$.
Using the identification
$\mathscr M\cong\mathcal O_\curve(S_1+\nu_1)$, trivialize
$\mathscr M$ near $\nu_1$ by the local frame $t_1^{-1}$,
and near $\nu_i$, $i=2,3,4$, by the local frame $1$.
These give trivializations
\begin{equation}\label{eq:triv_M-fibers}
\mathscr M|_{\nu_i}\cong\CC
\end{equation}
under which
\[
\operatorname{ev}_1(f)
=\lim_{z\to0}z f(t^{-1}(z)),
\qquad
\operatorname{ev}_i(f)=f(\nu_i),
\quad i=2,3,4.
\]
For $i=2,3,4$, set
\[
\rho_i:=\operatorname{ev}_1(f_i).
\]

\begin{lemma}
With respect to the basis $f_1,f_3/\rho_3$ of $H^0(\mathscr M)$ and the
trivializations~\eqref{eq:triv_M-fibers}, 
\[
\Delta_{1j}=-1,\qquad j=2,3,4,
\]
and
\[
\Delta_{ij}=\frac{f_i(\nu_j)}{\rho_i},
\qquad 2\leq i<j\leq4.
\]
\end{lemma}

\begin{proof}
The transpose of the matrix~\eqref{eq:ev_map} is
\[
\begin{bmatrix}
0&1&1&1\\
1&f_3(\nu_2)/\rho_3&0&f_3(\nu_4)/\rho_3
\end{bmatrix}.
\]
Therefore, $\Delta_{1j}=-1$ and
\[
\Delta_{ij}
=\frac{f_3(\nu_j)-f_3(\nu_i)}{\rho_3},
\qquad 2\leq i<j\leq4.
\]
Consider the meromorphic function
\[
g_i(\zeta):=\frac{f_3(\zeta)-f_3(\nu_i)}{\rho_3}
-\frac{f_i(\zeta)}{\rho_i}.
\]
Both terms evaluate to $1$ at
$\nu_1$, so their difference lies in
$H^0(\mathcal O_\curve(S_1))=\CC$.
Moreover, $g_i(\nu_i)=0$, so $g_i$ is identically zero. Evaluating at $\nu_j$ completes the proof.
\end{proof}

Substituting into the bilinear identity~\eqref{eq:bilinear-identity}, we obtain
\begin{equation}\label{eq:fay-rational-functions}
-\frac{f_2(\nu_4)}{\rho_2}=-\frac{f_3(\nu_4)}{\rho_3}
-\frac{f_2(\nu_3)}{\rho_2}.
\end{equation}

Write
\[
\theta_{ij}:=
\theta(\xi+\mu(\nu_i)+\mu(\nu_j)),
\qquad
R_i:=\lim_{z\to0}zH_i(t_1^{-1}(z)),
\quad i=2,3,4.
\]
The formula for $f_i$ gives
\[
\frac{f_i(\nu_j)}{\rho_i}
=
\frac{\theta_{11}\theta_{ij}}
     {\theta_{1i}\theta_{1j}}
\frac{H_i(\nu_j)}{R_i}.
\]
Substituting into~\eqref{eq:fay-rational-functions} and
multiplying by
$-\theta_{12}\theta_{13}\theta_{14}R_2/\theta_{11}H_2(\nu_4)$ gives
\begin{equation}\label{eq:fay-before-simplification}
\theta_{13}\theta_{24}
=
\frac{R_2H_3(\nu_4)}{R_3H_2(\nu_4)}
\theta_{12}\theta_{34}
+
\frac{H_2(\nu_3)}{H_2(\nu_4)}
\theta_{14}\theta_{23}.
\end{equation}
By uniqueness of the $a$-normalized differential of the third kind,
\[
\omega_{\nu_3-\nu_1}-\omega_{\nu_2-\nu_1}
=\omega_{\nu_3-\nu_2}.
\]
Therefore
\[
\frac{H_3(\zeta)}{H_2(\zeta)}
=
\exp\left(
\int_{\zeta_0}^{\zeta}\omega_{\nu_3-\nu_2}
\right),
\qquad
\frac{R_3}{R_2}
=
\exp\left(
\int_{\zeta_0}^{\nu_1}\omega_{\nu_3-\nu_2}
\right),
\]
and therefore
\[
\frac{R_2H_3(\nu_4)}{R_3H_2(\nu_4)}
=
\exp\left(
\int_{\nu_1}^{\nu_4}\omega_{\nu_3-\nu_2}
\right),\qquad
\frac{H_2(\nu_3)}{H_2(\nu_4)}
=
\exp\left(
\int_{\nu_4}^{\nu_3}\omega_{\nu_2-\nu_1}
\right).
\]
Hence~\eqref{eq:fay-before-simplification} becomes
\begin{equation}\label{eq:fay-third-kind}
\theta_{13}\theta_{24}
=
\theta_{12}\theta_{34}\exp\left(
\int_{\nu_1}^{\nu_4}\omega_{\nu_3-\nu_2}
\right)+
\theta_{14}\theta_{23}\exp\left(
\int_{\nu_4}^{\nu_3}\omega_{\nu_2-\nu_1}
\right), 
\end{equation}
which is Fay's trisecant identity in terms of
$a$-normalized differentials of the third kind.

\subsection{Truncated total toric \v Cech complexes} \label{sec:truncation}

The AZ partition functions $Z_{ij}^\AZ$ appearing in \cref{thm:bilinear_combinatorial} are elements of different determinant lines. In order to get an identity like \eqref{eq:bilinear_scalar} from \eqref{eq:bilinear-identity}, we need to trivialize these different determinant lines in a compatible way. Since the cohomology groups in \eqref{eq:AZ-cohomology-spaces} do not have a canonical choice of basis, we will instead define the compatible trivializations using toric \v Cech complexes, equivalently the augmented cellular chain complexes, which do have canonical coordinate bases.

Let $X^\bullet$ be a complex of sheaves on $\ts$. Let
\(\check C^\bullet(\cdot)\) denote the toric \v Cech complex functor. Applying $\check C^\bullet(\cdot)$ to a complex $X^\bullet$, we obtain a double complex $\check C^\bullet(X^\bullet)$ of vector spaces. Let
\(\operatorname{Tot}^\bullet(\cdot)\) denote the total-complex functor taking a double complex $\check C^\bullet(X^\bullet)$ to the complex $\operatorname{Tot}^\bullet(\check C^\bullet(X^\bullet))$ defined by
\[
\operatorname{Tot}^n(\check C^\bullet(X^\bullet)):= \bigoplus_{p+q=n} \check C^q(X^p), \qquad d_{\operatorname{Tot}^\bullet}:= d_{X^\bullet} + (-1)^p d_{\check C^\bullet}.
\]
Let $T^\bullet(X^\bullet):=\operatorname{Tot}^\bullet \circ \check C^\bullet(X^\bullet)$. The cohomology 
\[
\mathbb H^\bullet(X^\bullet):=H^\bullet \circ \operatorname{Tot}^\bullet \circ \check C^\bullet(X^\bullet)
\]
is called \emph{hypercohomology} of $X^\bullet$.

Let 
\[
X^\bullet :=[\mathcal E \xrightarrow{\kast} \mathcal F]
\]
denote the two-term complex with $\mathcal E$ (resp. $\mathcal F$) in degree $-1$ (resp. $0$).

\begin{lemma}\label{lem:can_isom_hypercohomology}
The complex $T^\bullet(X^\bullet)$ is acyclic, \emph{i.e.}
\[
\mathbb H^\bullet(X^\bullet)=0.
\]
There is a canonical isomorphism 
\[
(\CC,0)=\det \mathbb H^\bullet(X^\bullet)^{-1}\cong
\det H^1(\mathcal E)^{-1}\otimes\det H^1(\mathcal F)
\]
under which $1 \mapsto \det H^1(\kast)$.
\end{lemma}
\begin{proof}
We have a short exact sequence of complexes
\[
0 \to \mathcal F[0] \to X^\bullet \to \mathcal E[1] \to 0,
\]
applying $T^\bullet$ to which, we obtain the short exact sequence
\[
0 \to \check C^\bullet(\mathcal F)[0] \to T^\bullet(X^\bullet) \to \check C^\bullet(\mathcal E)[1] \to 0,
\]
which induces a long exact sequence of cohomology
\[
0 \to \mathbb H^0(X^\bullet) \to H^1(\mathcal E) \xrightarrow{H^1(\kast)} H^1(\mathcal F) \to \mathbb H^1(X^\bullet) \to 0.
\]
The other groups vanish by~\cref{lem:vanishing}. Since $H^1(\kast)$ is an isomorphism, $\mathbb H^\bullet(X^\bullet)=0$. Taking determinants, we obtain a canonical isomorphism
\[
\det \mathbb H^\bullet(X^\bullet)^{-1} \cong \det H^\bullet(\mathcal E) \otimes \det H^\bullet(\mathcal F)^{-1}
\]
under which $1 \mapsto \det H^1(\kast)$ by the same proof as \cref{prop:tau-cohomological}.
\end{proof}

We would like to use the isomorphism~\eqref{eq:det-cohomology} to identify the $\tau$-function with the canonical element
\begin{equation}\label{eq:det_inf}
1 \in (\CC,0)=\det T^\bullet(X^\bullet)^{-1}.
\end{equation}
However, this is not well-defined since the complex $T^\bullet(X^\bullet)$
is generally infinite-dimensional. To circumvent this, we consider 
a finite-dimensional subcomplex which is
quasi-isomorphic to it as follows. For $R>0$, consider the \emph{truncated toric \v Cech complex}
\[
\check C_R^\bullet(\cdot):=\bigoplus_{\left\|m\right\|_\infty<R} \check C^\bullet(\cdot)_m.
\]

Let
\[
d:=\max_{\e\in E(\graph)}
\|\llbracket\e\rrbracket\|_\infty.
\]
We replace the complex
\[
[\check C^\bullet(\mathcal E) \xrightarrow{\check C^\bullet(\kast)} \check C^\bullet(\mathcal F)]
\]
with the quasi-isomorphic subcomplex
\[
[\check C_R^\bullet(\mathcal E) \xrightarrow{\check C^\bullet(\kast)} \check C^\bullet_{R+d}(\mathcal F)]
\]
of finite dimensional vector spaces. Let 
$
T_R^\bullet(X^\bullet)
$
denote the total complex of this subcomplex.

We now give an equivalent description in terms
of augmented cellular chain complexes.
Define
\begin{align*}
\widetilde C_R^\bullet(\mathcal E)
&:=
\bigoplus_{\bl\in B(\graph)}
\bigoplus_{\left\|m\right\|_\infty < R}
\widetilde C_{1-\bullet}
(\Delta({\widetilde\bl}_m)), \\
\widetilde C_{R+d}^\bullet(\mathcal F)
&:=
\bigoplus_{\wh\in W(\graph)}
\bigoplus_{\left\|m\right\|_{\infty}<R+d}
\widetilde C_{1-\bullet}
(\Delta({\widetilde\wh}_m)).
\end{align*}
Let
\begin{equation}\label{eq:truncated-total-cellular}
\widetilde C_R^\bullet(X^\bullet)
:=
\operatorname{Tot}^\bullet
\left[
\widetilde C_R^\bullet(\mathcal E)
\to
\widetilde C_{R+d}^\bullet(\mathcal F)
\right].
\end{equation}
By~\eqref{eq:cech_cellular_isom}, we have
an isomorphism of complexes
\begin{equation}\label{eq:isom_trunc_complexes}
T_R^\bullet(X^\bullet)
\cong
\widetilde C_R^\bullet(X^\bullet).
\end{equation}
In particular, both complexes are acyclic
for $R$ sufficiently large, and their
determinant lines are canonically identified.

To summarize, in addition to~\eqref{eq:resps_tau_table-1}, the $\tau$-function admits two further representations
in terms of finite-dimensional complexes:
\[
\begin{array}{c|c|c}
\text{representation}
& \text{determinant line}
& \text{$\tau$-function}\\
\hline
\text{truncated toric \v Cech complex}
& \det T_R^\bullet(X^\bullet)^{-1}
& 1\\
\text{augmented cellular chain complex}
& \det \widetilde C_R(X^\bullet)^{-1}
& 1
\end{array}
\]
Unlike the spaces in~\eqref{eq:resps_tau_table-1}, the augmented
cellular chain complexes have distinguished coordinate bases indexed by the cells of the corresponding $+$-subgraphs, and therefore $\det \widetilde C_R(X^\bullet)^{-1}$ has a distinguished coordinate trivialization up to a sign.

\subsection{Coordinate trivializations}

Denote $\side_i:=\side(\alpha_i), D_i:=D_{\side(\alpha_i)}$ and
$\nu_i:=\nu_{\side(\alpha_i)}$. We write $X^\bullet$
for the two-term Kasteleyn complex associated with $c$ and set
\[
X_0^\bullet:=X^\bullet(D_1+D_3),\qquad
X_i^\bullet:=X_0^\bullet(-D_i),\qquad
X_{ij}^\bullet:=X_0^\bullet(-D_i-D_j).
\]
Then $X_{ij}^\bullet$ is the Kasteleyn complex associated to
\[
c_0:= c-\delta_{\side(\alpha_1)}-\delta_{\side(\alpha_3)}, \qquad c_{ij}=c_0+\delta_{\side(\alpha_i)}+\delta_{\side(\alpha_j)},
\]
Let $\mathscr M$ and $\mathscr L_{ij}$ be as in \cref{sec:bilinear-identity-spectral-curve}.

The short exact sequences of complexes
\[
0\rightarrow X_{ij}^\bullet
\rightarrow X_0^\bullet
\rightarrow X_0^\bullet|_{D_i\cup D_j}
\rightarrow0
\]
and
\[
0\rightarrow X_0^\bullet|_{D_i\cup D_j}
\rightarrow X_0^\bullet|_{D_i}
\oplus X_0^\bullet|_{D_j}
\rightarrow X_0^\bullet|_{D_i\cap D_j}
\rightarrow0
\]
induce short exact sequences of toric \v Cech complexes which give the commuting diagrams
\begin{equation}\label{eq:first-total-diagram}
\begin{tikzcd}[
    column sep=small,
    cells={nodes={font=\small}}
]
0 \arrow[r]
& T^\bullet(X_{ij}^\bullet)
  \arrow[r]\arrow[d]
& T^\bullet(X_0^\bullet)
  \arrow[r]\arrow[d]
& T^\bullet(
    X_0^\bullet|_{D_i\cup D_j})
  \arrow[r]\arrow[d]
& 0
\\
0 \arrow[r]
& \check C^\bullet(i_*\mathscr L_{ij})
  \arrow[r]
& \check C^\bullet(i_*\mathscr M)
  \arrow[r,"{(r_i,r_j)}"]
& \check C^\bullet(
    \mathscr M|_{\nu_i}\oplus
    \mathscr M|_{\nu_j}
  )
  \arrow[r]
& 0
\end{tikzcd}
\end{equation}
and
\begin{equation}\label{eq:second-total-diagram}
\begin{tikzcd}[
    column sep=small,
    cells={nodes={font=\small}}
]
0 \arrow[r]
& T^\bullet(
    X_0^\bullet|_{D_i\cup D_j})
  \arrow[r]\arrow[d]
& T^\bullet(
    X_0^\bullet|_{D_i})
  \oplus
  T^\bullet(
    X_0^\bullet|_{D_j})
  \arrow[r]\arrow[d]
& T^\bullet(
    X_0^\bullet|_{D_i\cap D_j})
  \arrow[r]\arrow[d]
& 0
\\
0 \arrow[r]
& \check C^\bullet(
    \mathscr M|_{\nu_i}\oplus
    \mathscr M|_{\nu_j}
  )
  \arrow[r,equals]
& \check C^\bullet(
    \mathscr M|_{\nu_i}\oplus
    \mathscr M|_{\nu_j}
  )
  \arrow[r]
& 0 \arrow[r]
& 0
\end{tikzcd}.
\end{equation}
Replacing the toric \v Cech complexes with their truncations (where $R$ is chosen sufficiently large) and using the isomorphisms~\eqref{eq:isom_trunc_complexes}, we obtain
\begin{equation}\label{eq:first-cellular-SES}
\begin{tikzcd}[
    column sep=small,
    cells={nodes={font=\small}}
]
0 \arrow[r]
& A_{ij}^\bullet
  \arrow[r]\arrow[d]
& A_0^\bullet
  \arrow[r]\arrow[d]
& P_{ij}^\bullet
  \arrow[r]\arrow[d]
& 0
\\
0 \arrow[r]
& \check C^\bullet(i_*\mathscr L_{ij})
  \arrow[r]
& \check C^\bullet(i_*\mathscr M)
  \arrow[r,"{(r_i,r_j)}"]
& \check C^\bullet(
    \mathscr M|_{\nu_i}\oplus
    \mathscr M|_{\nu_j}
  )
  \arrow[r]
& 0
\end{tikzcd}
\end{equation}
and
\begin{equation}\label{eq:second-cellular-SES}
\begin{tikzcd}[
    column sep=small,
    cells={nodes={font=\small}}
]
0 \arrow[r]
& P_{ij}^\bullet
  \arrow[r]\arrow[d]
& P_i^\bullet
  \oplus
  P_j^\bullet
  \arrow[r]\arrow[d]
& Q_{ij}^\bullet
  \arrow[r]\arrow[d]
& 0
\\
0 \arrow[r]
& \check C^\bullet(
    \mathscr M|_{\nu_i}\oplus
    \mathscr M|_{\nu_j}
  )
  \arrow[r,equals]
& \check C^\bullet(
    \mathscr M|_{\nu_i}\oplus
    \mathscr M|_{\nu_j}
  )
  \arrow[r]
& 0 \arrow[r]
& 0
\end{tikzcd}.
\end{equation}
where
\[
A_0^\bullet:=\widetilde C_R^\bullet(X_0^\bullet),\qquad
A_i^\bullet:=\widetilde C_R^\bullet(X_i^\bullet),\qquad
A_{ij}^\bullet:=\widetilde C_R^\bullet(X_{ij}^\bullet)=A_i^\bullet\cap A_j^\bullet,
\]
and 
\[
P_i^\bullet:=A_0^\bullet/A_i^\bullet,\qquad
P_{ij}^\bullet:=A_0^\bullet/A_{ij}^\bullet,\qquad
Q_{ij}^\bullet:=A_0^\bullet/(A_i^\bullet+A_j^\bullet).
\]
Taking determinants of~\eqref{eq:first-cellular-SES} and
\eqref{eq:second-cellular-SES}, we obtain an isomorphism
\begin{equation}\label{eq:cellular-det-isom}
(\det A_{ij}^\bullet)^{-1}\otimes(\det Q_{ij}^\bullet)
\xrightarrow{\ \cong\ }
(\det A_0^\bullet)^{-1}\otimes
(\det P_i^\bullet)\otimes
(\det P_j^\bullet)
\end{equation}
such that, by \cref{prop:compatiblity_det_chom}, the following diagram commutes:
\begin{equation}\label{eq:AZ-determinant-comparison-diagram}
\begin{tikzcd}[column sep=large, cells={nodes={font=\small}}]
(\det A_{ij}^\bullet)^{-1}\otimes(\det Q_{ij}^\bullet)
\arrow[r,"\cong"]\arrow[d,"\cong"']
&
(\det A_0^\bullet)^{-1}\otimes
(\det P_i^\bullet)\otimes
(\det P_j^\bullet)
\arrow[d,"\cong"]
\\
\det H^\bullet(\mathscr L_{ij})^{-1}
\arrow[r,"{\eqref{eq:det-isom-mij}}"']
&
\det H^0(\mathscr M)^{-1}\otimes
\mathscr M|_{\nu_i}\otimes\mathscr M|_{\nu_j}.
\end{tikzcd}
\end{equation}

The augmented cellular chain complexes have bases indexed by the vertices and edges of their $+$-subgraphs together with the generator corresponding to the empty cell. We choose the induced coordinate
bases for $A_0^\bullet$, $A_i^\bullet$, $A_{ij}^\bullet$, $P_i^\bullet$,
$P_{ij}^\bullet$ and $Q_{ij}^\bullet$, which gives coordinate trivializations for each of their determinant lines.

\begin{lemma}\label{lem:cellular-coordinate-trivializations}
The isomorphism~\eqref{eq:cellular-det-isom} identifies the coordinate trivializations of the two sides up to sign.
\end{lemma}
\begin{proof}
We look at the maps in
\[
0 \to A_{ij}^\bullet \to A^\bullet \to P_{ij}^\bullet \to 0, \qquad 0 \to P_{ij}^\bullet \to P_i^\bullet \oplus P_j^\bullet \to Q_{ij}^\bullet \to 0
\]
cell by cell. The following table lists when a cell in $\Delta(\widetilde{\vert})$ is removed upon
twisting by $-D_i$ or $-D_j$.

\[
\begin{array}{c|c|c}
\text{cell}
& \text{removed by }-D_i
& \text{removed by }-D_j\\
\hline
\text{empty cell}
& \text{never} & \text{never}\\[3pt]
\text{vertex }e_i
& \dabel^\circ(\widetilde\vert)_{\side_i}-(c_0)_{e_i}=0
& \text{never}\\[3pt]
\text{vertex }e_j
& \text{never}
& \dabel^\circ(\widetilde\vert)_{\side_j}-(c_0)_{e_j}=0\\[3pt]
\text{other vertex}
& \text{never} & \text{never}\\[3pt]
\text{edge incident to }e_i\text{ but not }e_j
& \dabel^\circ(\widetilde\vert)_{\side_i}-(c_0)_{e_i}=0
& \text{never}\\[3pt]
\text{edge incident to }e_j\text{ but not }e_i
& \text{never}
& \dabel^\circ(\widetilde\vert)_{\side_j}-(c_0)_{e_j}=0\\[3pt]
\text{edge incident to neither}
& \text{never} & \text{never}\\[3pt]
\text{edge }[e_i,e_j]\text{ (if adjacent)}
& \dabel^\circ(\widetilde\vert)_{\side_i}-(c_0)_{e_i}=0
& \dabel^\circ(\widetilde\vert)_{\side_j}-(c_0)_{e_j}=0
\end{array}
\]

For each cell, the corresponding
maps in the two short exact sequences are as follows (we omit the $0$'s on either side).

\[
\begin{array}{c|c|c}
\text{removed by}
&
A_{ij}^\bullet\to A^\bullet\to P_{ij}^\bullet
&
P_{ij}^\bullet\to P_i^\bullet\oplus P_j^\bullet
\to Q_{ij}^\bullet
\\
\hline
\text{neither}
&
\CC\xrightarrow{1}\CC\to0
&
0\to0\to0
\\[5pt]
-D_i\text{ only}
&
0\to\CC\xrightarrow{1}\CC
&
\CC\xrightarrow{(1,0)}\CC\oplus0\to0
\\[5pt]
-D_j\text{ only}
&
0\to\CC\xrightarrow{1}\CC
&
\CC\xrightarrow{(0,1)}0\oplus\CC\to0
\\[5pt]
\text{both}
&
0\to\CC\xrightarrow{1}\CC
&
\CC\xrightarrow{\binom{1}{1}}\CC^2
\xrightarrow{(1,-1)}\CC
\end{array}
\]
In all four cases, the determinant isomorphisms
associated with the short exact sequences preserve
the coordinate trivializations up to sign. This is clear for all except
\[
\CC\xrightarrow{\binom{1}{1}}\CC^2
\xrightarrow{(1,-1)}\CC.
\]
Let $\varepsilon_1, (\varepsilon_2,\varepsilon_3)$ and $\varepsilon_4$ denote the coordinate bases of the three spaces from left to right respectively. Then the isomorphism
\[
\det \CC \otimes \det \CC \to \det \CC^2
\]
is given by \[\varepsilon_1 \otimes \varepsilon_4 \mapsto (\varepsilon_2+\varepsilon_3) \wedge \varepsilon_2 = -\varepsilon_2 \wedge \varepsilon_3.\]
Since the maps decompose as direct sums of these cell by cell sequences, the determinant isomorphism \eqref{eq:cellular-det-isom} preserves the coordinate trivializations up to sign.
\end{proof}

\subsection{Coordinate trivializations under cohomology}

We first consider the complexes $A_{ij}^\bullet$. By \cref{lem:can_isom_hypercohomology} and \eqref{eq:AZ-cohomology-spaces}, we have a canonical isomorphism
\begin{equation}\label{eq:can_isom_vs_to_trunc}
\det\mathcal V_B^{-1}\otimes\det\mathcal V_W
\cong \det\mathbb H(X^\bullet)^{-1}\cong
\det\widetilde C_R^\bullet(X^\bullet)^{-1}.
\end{equation}

\begin{lemma}\label{lem:AZpartition-triv}
The trivialization of
$\det\mathcal V_B^{-1}\otimes\det\mathcal V_W$
induced by the bases~\eqref{eq:bais} coincides,
up to sign, with the coordinate trivialization
under the canonical isomorphism~\eqref{eq:can_isom_vs_to_trunc}. In particular, under the coordinate trivialization, the $\tau$-function is equal to $\pm Z^\AZ$.
\end{lemma}

\begin{proof}
It suffices to check the compatibility of trivializations for each vertex $\widetilde\vert\in V(\widetilde\graph)$ separately, \emph{i.e.} under the isomorphism
\begin{equation}\label{eq:isom_cohom_comp}
\det\widetilde H_0(\Delta(\widetilde\vert))^{-1}\cong \det\widetilde C_{1-\bullet}(\Delta(\widetilde\vert)).
\end{equation}
The isomorphism~\eqref{eq:isom_cohom_comp} is obtained
by taking determinants of the short exact sequences
\[
0 \to \im\partial \to \ker\operatorname{aug}
\to \widetilde H_0(\Delta(\widetilde\vert)) \to 0,
\]
\[
0 \to \ker\operatorname{aug}
\to \CC^{V(\Delta(\widetilde\vert))} \to \CC \to 0,
\]
\[
0 \to 0 \to \CC^{E(\Delta(\widetilde\vert))}
\xrightarrow{\partial} \im\partial \to 0.
\]
From the first sequence, we obtain the isomorphism
\begin{align*}
\det \widetilde H_0(\Delta(\widetilde\vert))^{-1}
&\to \det \ker \operatorname{aug}^{-1} \otimes \det \im \partial\\
\left(\bigwedge_{i=1}^r (I_i-I_0)\right)^{-1}
&\mapsto
\left(
\bigwedge_{i=1}^r (v_i-v_0)
\wedge \bigwedge_{e \in E(\Delta(\widetilde\vert))}\partial e
\right)^{-1}
\otimes \bigwedge_{e \in E(\Delta(\widetilde\vert))}\partial e.
\end{align*}
From the second sequence, we obtain
\begin{align*}
\det \ker \operatorname{aug}^{-1}
&\to {(\det \CC^{V(\Delta(\widetilde\vert))})}^{-1}\otimes \det \CC\\
\left(
\bigwedge_{i=1}^r (v_i-v_0)
\wedge \bigwedge_{e \in E(\Delta(\widetilde\vert))}\partial e
\right)^{-1}
&\mapsto
\left(
\bigwedge_{i=1}^r (v_i-v_0)
\wedge \bigwedge_{e \in E(\Delta(\widetilde\vert))}\partial e
\wedge v_0
\right)^{-1}
\otimes \varnothing.
\end{align*}
Here $\varnothing$ denotes the augmentation cell. The third sequence gives the isomorphism
\[
\det \CC^{E(\Delta(\widetilde\vert))} \to \det \im \partial,
\qquad
\bigwedge_{e\in E(\Delta(\widetilde\vert))}e
\mapsto \bigwedge_{e \in E(\Delta(\widetilde\vert))}\partial e.
\]
Combining the three, we get that~\eqref{eq:isom_cohom_comp} is given by
\[
\left(\bigwedge_{i=1}^r (I_i-I_0)\right)^{-1}
\mapsto
\bigwedge_{e \in E(\Delta(\widetilde\vert))} e
\otimes
\left(
\bigwedge_{i=1}^r (v_i-v_0)
\wedge \bigwedge_{e \in E(\Delta(\widetilde\vert))}\partial e
\wedge v_0
\right)^{-1}
\otimes \varnothing.
\]
Expanding
\[
\left(
\bigwedge_{i=1}^r (v_i-v_0)
\wedge \bigwedge_{e \in E(\Delta(\widetilde\vert))}\partial e
\wedge v_0
\right)^{-1}
=
\pm\left(\bigwedge_{v \in V(\Delta(\widetilde\vert))}v\right)^{-1},
\]
completes the proof.
\end{proof}

Now we turn to $Q_{ij}^\bullet$.
\begin{lemma}\label{lemma:Q}
The complex $Q_{ij}^\bullet$ is acyclic. Under
the coordinate trivialization of
$\det Q_{ij}^\bullet$, its canonical
element is equal to
\[
\begin{cases}
\pm\wt(M_v),
&\text{if }\side_i\cap\side_j=v\in V(N),\\
1,&\text{if }\side_i\cap\side_j=\varnothing.
\end{cases}
\]
\end{lemma}

\begin{proof}
If $\side_i$ and $\side_j$ are not adjacent,
then $Q_{ij}^\bullet=0$ and the result is immediate. Otherwise, let $v=\side_i\cap\side_j$. Without loss of generality, we may assume that 
\[
\side_i = (0,1) \to (0,0), \qquad \side_j=(0,0) \to (1,0), \qquad v=\side_i\cap\side_j=(0,0),
\]
and that the corresponding local charts are given by~\eqref{eq:toric_charts}. Recall that the torus fixed point
$
p_v = D_i \cap D_j = (0,0)
$
in the chart $U_v$.
By the identification with the toric \v Cech
complex, we have
\[
Q_{ij}^\bullet\cong
T_R^\bullet(X_0^\bullet|_{p_v}).
\]
Since the sheaves $\mathcal E(D_1+D_3)|_{p_v}$ and
$\mathcal F(D_1+D_3)|_{p_v}$ are supported at $p_v$, their toric \v Cech complexes
are concentrated in degree $0$ and coincide with
their spaces of global sections. Therefore
\[
Q_{ij}^\bullet
\cong T^\bullet(X_0^\bullet|_{p_v})
\cong
\left[
H^0(\mathcal E(D_1+D_3)|_{p_v})
\xrightarrow{\kast(0,0)}
H^0(\mathcal F(D_1+D_3)|_{p_v})
\right].
\]
These identifications clearly preserve the coordinate
trivializations. Since
\[
\det\kast(0,0)
=\mathsf P(0,0)
=\pm\wt(M_v),
\]
the complex is acyclic and its canonical
element agrees with $\pm\wt(M_v)$ under the
coordinate trivialization.
\end{proof}

\subsection{\texorpdfstring{Proof of \cref{thm:bilinear_combinatorial}}{Proof of the combinatorial bilinear identity}} \label{sec:proof-bilinear-combinatorial}
We first show that the combinatorial bilinear identity~\eqref{eq:bilinear_scalar} holds up to signs.

Let $a_0, a_{i}, a_{ij}, p_i$ and $q_{ij}$ denote the elements giving the coordinate trivializations of the inverse determinants of $A_0^\bullet$, $A_i^\bullet$, $A_{ij}^\bullet$, $P_i^\bullet$ and $Q_{ij}^\bullet$ respectively. By \cref{lem:AZpartition-triv,lemma:Q}, the canonical element of
$
(\det A_{ij}^\bullet)^{-1}\otimes
(\det Q_{ij}^\bullet)
$
is
\[
\pm\wt(M_{ij})Z_{ij}^\AZ a_{ij} \otimes q_{ij}^{-1}.
\]
By \cref{lem:cellular-coordinate-trivializations}, under this isomorphism~\eqref{eq:cellular-det-isom}, the canonical element becomes
\[
\pm\wt(M_{ij})Z_{ij}^\AZ a_{0} \otimes p_{i}^{-1} \otimes p_j^{-1}.
\]
Let $n$ and $n_i$ denote any elements of $\det H^0(\mathscr M)$ and $\mathscr M|_{\nu_i}$ respectively. Under 
\[
(\det A_0^\bullet)^{-1}\otimes
(\det P_i^\bullet)\otimes
(\det P_j^\bullet) \xrightarrow{\cong}
\det H^0(\mathscr M)^{-1}\otimes
\mathscr M|_{\nu_i}\otimes\mathscr M|_{\nu_j},
\]
we obtain
\[
\Delta_{ij}=\varepsilon_{ij}\xi \zeta_i \zeta_j \wt(M_{ij})Z_{ij}^\AZ  n^{-1}\otimes n_i \otimes n_j
\]
for some $\xi, \zeta_i, \zeta_j \in \CC$ and $\varepsilon_{ij}\in\{\pm1\}$. Therefore under the trivialization
\[
 \det H^0(\mathscr M)^{-2}\otimes
 \mathscr M|_{\nu_1}\otimes\mathscr M|_{\nu_2}
 \otimes\mathscr M|_{\nu_3}\otimes\mathscr M|_{\nu_4} \cong \CC,\qquad n^{-2} \otimes n_1\otimes n_2 \otimes n_3 \otimes n_4 \mapsto 1,
\]
cancelling the common factor $\xi^2\zeta_1\zeta_2\zeta_3\zeta_4$, the bilinear identity
\eqref{eq:bilinear-identity} becomes
\[
\begin{aligned}
\varepsilon_{13}\varepsilon_{24}Z_{13}^\AZ Z_{24}^\AZ
&=
\varepsilon_{12}\varepsilon_{34}\wt(M_{12})\wt(M_{34})
Z_{12}^\AZ Z_{34}^\AZ\\
&\quad{}+\varepsilon_{14}\varepsilon_{23}\wt(M_{14})\wt(M_{23})
Z_{14}^\AZ Z_{23}^\AZ,
\end{aligned}
\]
where we used
$\wt(M_{13})=\wt(M_{24})=1$.
Thus~\eqref{eq:bilinear_scalar} holds up to signs.

To determine the signs, we use the positivity properties
of theta functions on simple Harnack curves (or more generally M-curves) shown in
\cite[Section~2]{BCT22}. By \cite[Lemma~11]{BCT22}, the period matrix $\Omega$ is purely imaginary. Let
$\mathbf{1}=(1,\ldots,1)\in\ZZ^g$.
By \cite[Lemma~19]{BCT22}, the vector of Riemann constants
satisfies
\[
\Delta\in\RR^g/\ZZ^g+\frac12\Omega\mathbf{1}.
\]
Since
$S_1$ is a standard divisor, \cite[Lemma~15(4)]{BCT22}
gives
\[
\mu(S_1)\in\RR^g/\ZZ^g+\frac12\Omega\mathbf{1}
\]
Thus we may choose a lift
\[
\xi=\Delta-\mu(S_1)-\mu(\nu_1) \in \RR^g.
\]
Without loss of generality, assume that $\zeta_0$ lies in the arc of the outer oval $O_0$ between $\nu_1$ and $\nu_4$. Choose paths as follows. For $\nu_1$, take the positively oriented arc along $O_0$ from $\zeta_0$ to $\nu_1$. For $\nu_i, 2\leq i\leq4$, take the negatively oriented arc along $O_0$ from $\zeta_0$ to $\nu_i$. By \cite[Lemma~15(3)]{BCT22}, $\mu(\nu_i) \in \RR^g$, and therefore all arguments $\xi+\mu(\nu_i)+\mu(\nu_j)$ of the theta function are real. By
\cite[Lemma~18(2)]{BCT22},
\begin{equation}\label{eq:theta-positivity}
\theta_{ij}>0,
\qquad 1\leq i,j\leq 4.
\end{equation}
Moreover
\begin{equation}\label{eq:third-kind-positivity}
\exp\left(
\int_{\nu_1}^{\nu_4}\omega_{\nu_3-\nu_2}
\right)>0,
\qquad
\exp\left(
\int_{\nu_4}^{\nu_3}\omega_{\nu_2-\nu_1}
\right)>0,
\end{equation}
since the third-kind differentials are real and the integrals are taken along real paths.

By \cref{sec:bilinear-fay}, there is a constant
$\lambda\in\CC^\times$ such that
\begin{align*}
\varepsilon_{13}\varepsilon_{24}
Z_{13}^\AZ Z_{24}^\AZ
&=\lambda\theta_{13}\theta_{24},\\
\varepsilon_{12}\varepsilon_{34}
\wt(M_{12})\wt(M_{34})
Z_{12}^\AZ Z_{34}^\AZ
&=\lambda\theta_{12}\theta_{34}
\exp\left(
\int_{\nu_1}^{\nu_4}\omega_{\nu_3-\nu_2}
\right),\\
\varepsilon_{14}\varepsilon_{23}
\wt(M_{14})\wt(M_{23})
Z_{14}^\AZ Z_{23}^\AZ
&=\lambda\theta_{14}\theta_{23}
\exp\left(
\int_{\nu_4}^{\nu_3}\omega_{\nu_2-\nu_1}
\right).
\end{align*}
By \eqref{eq:theta-positivity} and
\eqref{eq:third-kind-positivity}, the three
expressions multiplying $\lambda$ are
positive real numbers. Since the partition
functions and weights are also positive, the three complex numbers
\[
\frac{\varepsilon_{13}\varepsilon_{24}}{\lambda}, \qquad
\frac{\varepsilon_{12}\varepsilon_{34}}{\lambda}, \qquad
\frac{\varepsilon_{14}\varepsilon_{23}}{\lambda}
\]
are positive real numbers with the same magnitude and thus equal. Cancelling, we obtain
\[
Z_{13}^\AZ Z_{24}^\AZ
=
\wt(M_{12})\wt(M_{34})
Z_{12}^\AZ Z_{34}^\AZ
+
\wt(M_{14})\wt(M_{23})
Z_{14}^\AZ Z_{23}^\AZ,
\]
completing the proof.

\section{Inverting the Kasteleyn matrix}

We first describe the procedure to compute the inverse Kasteleyn matrix and then illustrate it using the example of the uniform Aztec diamond.

\begin{enumerate}
\item \textbf{Construct the Kasteleyn morphism.}
Determine the bundles $\mathcal E,\mathcal F$ and the short exact sequence
\begin{equation}\label{eq:SES:kast-eg}
0 \to \mathcal E \xrightarrow{\kast} \mathcal F
  \xrightarrow{q} \iota_*\mathscr L \to 0.
\end{equation}
Under the black and white vertex basis identifications, the induced map
$H^1(\kast)$ is the finite Kasteleyn matrix $\kast^{\AZ}$.

On the affine toric cover, \eqref{eq:SES:kast-eg} gives the following
commutative diagram with exact rows. In the rightmost column,
$\check C^\bullet(\mathscr L)$ is computed on the induced cover of
$\curve$.
\begin{equation}\label{eq:inverse-cech-diagram}
\begin{tikzcd}
& 0 \arrow[d] & 0 \arrow[d] & 0 \arrow[d] &\\
0 \arrow[r]
  & \check C^0(\mathcal E) \arrow[r,"\kast"] \arrow[d,"d^0"']
  & \check C^0(\mathcal F) \arrow[r,"q"] \arrow[d,"d^0"']
  & \check C^0(\mathscr L) \arrow[r] \arrow[d,"d^0"']
  & 0 \\
0 \arrow[r]
  & \check C^1(\mathcal E) \arrow[r,"\kast"']
  & \check C^1(\mathcal F) \arrow[r,"q"']
  & \check C^1(\mathscr L) \arrow[r]\arrow[d]
  & 0\\
  &&&0&
\end{tikzcd}
\end{equation}

\item \textbf{Represent a white basis vector.}
Fix a white vertex $\widetilde\wh$ and choose a cocycle
$\beta_{\widetilde\wh}\in\check C^1(\mathcal F)$ representing
$e_{\widetilde\wh}$. We compute the $\widetilde\wh$-column of
$(\kast^{\AZ})^{-1}$ by lifting this class to $H^1(\mathcal E)$.

\item \textbf{Solve the equation on the spectral curve.}
The obstruction to lifting $\beta_{\widetilde\wh}$ through $\kast$
as a cochain is its image $q(\beta_{\widetilde\wh})$.
Find a $0$-cochain $s\in\check C^0(\mathscr L)$ satisfying
\begin{equation}\label{eq:inverse-spectral-equation}
d^0s=q(\beta_{\widetilde\wh}).
\end{equation}
Since $q(\beta_{\widetilde\wh})$ is a cocycle, the vanishing of
$H^1(\mathscr L)$ gives existence. Two solutions differ by a global
section of $\mathscr L$, so the vanishing of $H^0(\mathscr L)$ gives
uniqueness. In the contour formula below, integration against the
Cauchy kernel computes $s$ and supplies the first contour integral.

\item \textbf{Correct the white cocycle and lift it through $\kast$.}
Choose a chartwise lift $\widetilde s\in\check C^0(\mathcal F)$ of $s$.
By \eqref{eq:inverse-spectral-equation} and commutativity of
\eqref{eq:inverse-cech-diagram},
\[
q(\beta_{\widetilde\wh}-d^0\widetilde s)
=q(\beta_{\widetilde\wh})-d^0s=0.
\]
Exactness of the lower row therefore gives a unique cochain
$\gamma_{\widetilde\wh}\in\check C^1(\mathcal E)$ satisfying
\begin{equation}\label{eq:inverse-surface-lift}
\kast\gamma_{\widetilde\wh}
=\beta_{\widetilde\wh}-d^0\widetilde s.
\end{equation}

The upper square computes the correction, and the bottom row lifts the corrected cocycle.
\[
\begin{tikzcd}
  & \widetilde s \arrow[r,mapsto,"q"] \arrow[d,mapsto,"d^0"']
  & s \arrow[d,mapsto,"d^0"] \\
  & d^0\widetilde s \arrow[r,mapsto,"q"]
  & q(\beta_{\widetilde\wh}) \\
\gamma_{\widetilde\wh} \arrow[r,mapsto,"\kast"']
  & \beta_{\widetilde\wh}-d^0\widetilde s \arrow[r,mapsto,"q"']
  & 0
\end{tikzcd}
\]
Applying $d^1$ to \eqref{eq:inverse-surface-lift} gives
$\kast d^1\gamma_{\widetilde\wh}=0$, so injectivity of $\kast$ implies
that $\gamma_{\widetilde\wh}$ is a cocycle. Any other lift of $s$
has the form $\widetilde s+\kast t$ and changes
$\gamma_{\widetilde\wh}$ by $-d^0t$. Thus its cohomology class is
independent of the lift.

\item \textbf{Extract the black coordinate.}
Passing to cohomology in \eqref{eq:inverse-surface-lift} gives
$H^1(\kast)[\gamma_{\widetilde\wh}]=e_{\widetilde\wh}$.
Pairing with the coordinate functional dual to the black basis vector
$e_{\widetilde\bl}$ gives the matrix entry
\begin{equation}\label{eq:inverse-black-coordinate}
(\kast^{\AZ})^{-1}_{\widetilde\bl,\widetilde\wh}
=e_{\widetilde\bl}^{\vee}([\gamma_{\widetilde\wh}]).
\end{equation}

\end{enumerate}

\subsection{The Aztec diamond}
\label{sec:aztec-inverse}

We compute the inverse Kasteleyn matrix of the uniform Aztec diamond of order $n\ge1$. We use the Newton polygon, fundamental rectangle and reference face of \cref{fig:square-fundamental-newton,fig:square-AZ-c3-regions} and take $c=(n,-n,0,0)$. 

\subsubsection{Step 1. Construct the Kasteleyn morphism}

The toric surface is $\ts=\mathbb P^1\times\mathbb P^1$. For $a,b\in\{0,\infty\}$, let
\[
 D_{z=a}:=\{a\}\times\mathbb P^1,\qquad
 D_{w=b}:=\mathbb P^1\times\{b\}.
\]
We use the order $(D_{w=0},D_{z=\infty},D_{w=\infty},D_{z=0})$
for the side-valued Abel map of~\cref{sec:side-valued-abel}. With the reference face in~\cref{fig:square-fundamental-newton}, we obtain
\[\dabel^\circ(\widetilde\bl_0)=(-1,-1,-1,0),\qquad \dabel^\circ(\widetilde\wh_0)=(0,-1,-1,1).\]
Substituting these values in~\eqref{eq:vertex-bundles} gives
\[
\begin{aligned}
\mathcal E&=\mathcal O_\ts(-(n+1)D_{w=0}+(n-1)D_{z=\infty}-D_{w=\infty}),\\
\mathcal F&=\mathcal E(D_{z=0}+D_{w=0})\\
&=\mathcal O_\ts(-nD_{w=0}+(n-1)D_{z=\infty}-D_{w=\infty}+D_{z=0}).
\end{aligned}
\]
The Kasteleyn morphism is
\begin{equation}\label{eq:az-scalar-kast}
\kast(z,w)=\charpoly(z,w)=1+z^{-1}+z^{-1}w^{-1}-w^{-1}.
\end{equation}

By~\eqref{eq:curve_P}, the spectral curve is the graph of
\begin{equation}\label{eq:az-param}
w=u(z):=\frac{z-1}{z+1}.
\end{equation}
Let $p_{z=a}:=\curve\cap D_{z=a}$ and $p_{w=b}:=\curve\cap D_{w=b}$.
Since $\kast$ is scalar and cuts out $\curve$, the quotient map $q$
in~\eqref{eq:SES:kast-eg} is restriction to $\curve$, and
\begin{equation}\label{eq:az-spectral-bundle}
\mathscr L=\mathcal F|_\curve
=\mathcal O_\curve(-np_{w=0}+(n-1)p_{z=\infty}-p_{w=\infty}+p_{z=0}).
\end{equation}
Thus $\curve\cong\PP^1$ and $\deg\mathscr L=-1$, so
$H^0(\mathscr L)=H^1(\mathscr L)=0$.

\subsubsection{Step 2. Represent a white basis vector}

We index the black vertices of the Aztec diamond by
\[
\widetilde\bl_{i,j} = (i,j), \qquad 0 \leq i <n,\quad 0 \leq j \leq n,
\]
and the white vertices by
\[
\widetilde\wh_{k,\ell}
=(k+\tfrac12,\ell+\tfrac12),
\qquad -1\le k<n,\quad 0\le\ell<n.
\]
By~\eqref{eq:kast-H1-AZ}, the finite Kasteleyn matrix is the map
\[
H^1(\kast):H^1(\mathcal E)\rightarrow H^1(\mathcal F).
\]

\begin{figure}[htbp]
\noindent\includegraphics{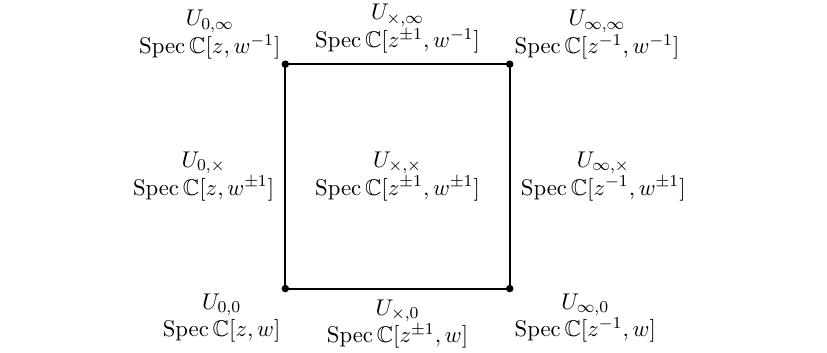}
\caption{
Toric charts for the square Newton polygon of \cref{fig:square-fundamental-newton}.
The two indices refer to $z$ and $w$, respectively, and $\times$
denotes an invertible coordinate. Each side chart is the intersection
of the charts at its endpoints.
}
\label{fig:square-newton-charts}
\end{figure}

In the toric \v Cech complex of~\eqref{eq:toric-cech-weight}, order the
vertex charts of~\cref{fig:square-newton-charts} counterclockwise from
$U_{0,0}$ and the side charts counterclockwise from $U_{\times,0}$.
With this convention,
\[
d^0s=(s_{0,0}-s_{\infty,0},\ s_{\infty,0}-s_{\infty,\infty},\
      s_{\infty,\infty}-s_{0,\infty},\ s_{0,\infty}-s_{0,0}),
\qquad d^1\beta=\sum_{r=1}^4\beta_r.
\]
Fix a white vertex $\widetilde\wh_{k,\ell}$ and write
$\beta_{k,\ell}$ for $\beta_{\widetilde\wh_{k,\ell}}$.
Since $0\le\ell<n$, the monomial $z^kw^\ell$ fails the order
condition for $\mathcal F$ along both $D_{w=0}$ and $D_{w=\infty}$.
Since $-1\le k<n$, it satisfies the conditions along both $z$-divisors.
Thus the degree-zero term of the weight-$(k,\ell)$ complex vanishes,
and only $U_{\infty,\times}$ and $U_{0,\times}$ contribute in degree one.
On these two summands $d^1$ is addition. Hence the white basis class
of~\eqref{eq:AZ-cohomology-spaces} is
\begin{equation}\label{eq:cocycle_wkl}
e_{\widetilde\wh_{k,\ell}}=[\beta_{k,\ell}],\qquad
\beta_{k,\ell}=(0,z^kw^\ell,0,-z^kw^\ell).
\end{equation}

\subsubsection{Step 3. Solve the equation on the spectral curve}

By~\eqref{eq:az-spectral-bundle}, equation~\eqref{eq:inverse-spectral-equation}
reads $d^0s=\beta_{k,\ell}|_\curve$. Put
\[
V_0:=\curve\setminus\{p_{w=\infty}\},\qquad
V_\infty:=\curve\setminus\{p_{w=0}\}.
\]
For each $b\in\{0,\infty\}$, the sections $s_{0,b}$ and
$s_{\infty,b}$ on $U_{0,b} \cap \curve$ and $U_{\infty,b} \cap \curve$ respectively agree on their overlap and hence glue to a section
$s_b\in\Gamma(V_b,\mathscr L)$. The remaining equation is
\begin{equation}\label{eq:az-jump}
s_0-s_\infty=z^kw^\ell|_\curve
\qquad\text{on }V_0\cap V_\infty.
\end{equation}
By~\eqref{eq:az-spectral-bundle}, regularity on $V_0$ and $V_\infty$
amounts to the bounds
\begin{equation}\label{eq:divisor-constraints}
    \begin{aligned}
\operatorname{div}(s_0)|_{V_0}
&\ge n p_{w=0}-(n-1)p_{z=\infty}-p_{z=0},\\
\operatorname{div}(s_\infty)|_{V_\infty}
&\ge p_{w=\infty}-(n-1)p_{z=\infty}-p_{z=0}.
\end{aligned}
\end{equation}

Write $z_1,z_2$ for the $z$-coordinates on the two factors of $\curve\times\curve$. In this coordinate the Cauchy kernel of $\mathscr L$ is
\begin{equation}\label{eq:az-cauchy}
S(z_1,z_2)=\frac{1}{2\pi i}\frac{f(z_1)}{f(z_2)}\frac{dz_2}{z_2-z_1},
\qquad f(z)=\frac{(z-1)^n(z+1)}{z}.
\end{equation}
Let $C_\wh$ be a small counterclockwise circle about $z=1$, the point $p_{w=0}$. Set $h(z)=z^k u(z)^\ell$, the jump in~\eqref{eq:az-jump}, and let $R$ be the principal part of $h/f$ at $1$. Taking residues in $z_2$ gives
\begin{equation}\label{eq:az-cauchy-branches}
\int_{C_\wh}S(z_1,z_2)h(z_2)
=\begin{cases}
-f(z_1)R(z_1), & z_1\text{ outside }C_\wh,\\
-f(z_1)R(z_1)+h(z_1), & z_1\text{ inside }C_\wh.
\end{cases}
\end{equation}
The rational functions $s_\infty=-fR$ and $s_0=h-fR$ therefore have the prescribed jump. At $1$, the function $s_0=f(h/f-R)$ vanishes to order at least $n$. At $-1$, the factor $z+1$ forces $s_\infty$ to vanish. At $0$ both functions have at most a simple pole, since $k\ge-1$, and at infinity both grow as $O(z^{n-1})$, since $R(z)=O(z^{-1})$ and $k<n$. These are precisely the bounds required in~\eqref{eq:divisor-constraints}.

\subsubsection{Step 4. Correct the white cocycle and lift it through $\kast$}

For $a\in\{0,\infty\}$, take
\begin{equation}\label{eq:az-chart-lifts}
\widetilde s_{a,0}=w^n u(z)^{-n}s_0(z),\qquad
\widetilde s_{a,\infty}=w^{-1}u(z)s_\infty(z).
\end{equation}
By~\eqref{eq:az-param}, these restrict to $s_0$ and $s_\infty$,
respectively. To check regularity, it suffices to show that both
$u^{-n}s_0$ and $u s_\infty$ belong to
$z^{-1}\CC[z]\cap z^{n-1}\CC[z^{-1}]$.
At $z=1$, the zero of $s_0$ cancels the pole of $u^{-n}$, and
$s_\infty=s_0-h$ is regular. At $z=-1$, the zero of $s_\infty$
cancels the pole of $u$, and $s_0=s_\infty+h$ has a pole of order
at most $\ell<n$, canceled by $u^{-n}$. The bounds at $0$ and
$\infty$ follow from~\eqref{eq:divisor-constraints}, since $u$ is
finite and nonzero at both points.

The lifts in~\eqref{eq:az-chart-lifts} agree on $U_{\times,0}$ and
$U_{\times,\infty}$. Thus~\eqref{eq:inverse-surface-lift} gives the cocycle
\begin{equation}\label{eq:az-regular-preimage}
\gamma_{k,\ell}
=\frac{\beta_{k,\ell}-d^0\widetilde s}{\charpoly}
=(0,Q_{k,\ell},0,-Q_{k,\ell})\in\check C^1(\mathcal E),
\end{equation}
where
\begin{equation}\label{eq:az-Q}
Q_{k,\ell}(z,w)
=
\frac{
 z^kw^\ell
 -w^n u(z)^{-n} s_0(z)
 +w^{-1}u(z)s_\infty(z)
}{
 1+z^{-1}+z^{-1}w^{-1}-w^{-1}
}.
\end{equation}
\subsubsection{Step 5. Extract the black coordinate}

For a black vertex $\widetilde\bl_{i,j}$, the same weight-space
calculation as in Step~2, now for $\mathcal E$, gives
\begin{equation}\label{eq:az-black-basis}
e_{\widetilde\bl_{i,j}}=[\alpha_{i,j}],\qquad
\alpha_{i,j}=(0,z^iw^j,0,-z^iw^j).
\end{equation}
There are no degree-zero cochains of this weight, so the coefficient
of $z^iw^j$ in the second component of~\eqref{eq:az-regular-preimage}
is the black coordinate in~\eqref{eq:inverse-black-coordinate}. Hence
\begin{equation}\label{eq:az-coefficient}
(\kast^\AZ)^{-1}_{\widetilde\bl_{i,j},\widetilde\wh_{k,\ell}}
=[z^iw^j]Q_{k,\ell}
=\res_{z=0}\frac{dz}{z^{i+1}}
 \res_{w=0}Q_{k,\ell}(z,w)\frac{dw}{w^{j+1}}.
\end{equation}
To evaluate the inner residue in~\eqref{eq:az-coefficient}, use~\eqref{eq:az-scalar-kast} and~\eqref{eq:az-param} to expand
\[
\frac{1}{\charpoly(z,w)}
=\frac{z}{z+1}\frac{w}{w-u(z)}
=-\frac{z}{z+1}\sum_{r\ge1}\frac{w^r}{u(z)^r}.
\]
Since $j\le n$, the term $w^nu(z)^{-n}s_0(z)$ in the numerator
of~\eqref{eq:az-Q} contributes zero. The term $w^{-1}u(z)s_\infty(z)$
contributes for every $j$, and the term $z^kw^\ell$ contributes
precisely when $j>\ell$. Thus
\begin{equation}\label{eq:az-inner-residue}
\res_{w=0}Q_{k,\ell}(z,w)\frac{dw}{w^{j+1}}
=-\frac{z}{(z+1)u(z)^j}
 \left(s_\infty(z)+\mathbf 1_{\{j>\ell\}}z^ku(z)^\ell\right).
\end{equation}

Let $C_\bl$ be a small counterclockwise circle about $0$, with
closed interior disjoint from that of $C_\wh$. For $z_1\in C_\bl$,
the exterior branch in~\eqref{eq:az-cauchy-branches} gives
\[
s_\infty(z_1)
=\int_{C_\wh}S(z_1,z_2)\,z_2^k u(z_2)^\ell.
\]
Writing the remaining residue as an integral over $C_\bl$ and
substituting~\eqref{eq:az-cauchy} and~\eqref{eq:az-param} into~\eqref{eq:az-inner-residue}, we obtain
\begin{equation}\label{eq:az-inverse-contours}
\begin{aligned}
(\kast^\AZ)^{-1}_{\widetilde\bl_{i,j},\widetilde\wh_{k,\ell}}
={}&-\frac{1}{(2\pi i)^2}
\int_{C_\bl}dz_1\int_{C_\wh}dz_2\,
\frac{z_2^{k+1}}{z_1^{i+1}}
\frac{(z_1+1)^j(z_1-1)^{n-j}}
     {(z_2+1)^{\ell+1}(z_2-1)^{n-\ell}}
\frac{1}{z_2-z_1}\\
&-\frac{\mathbf 1_{\{j>\ell\}}}{2\pi i}
\int_{C_\bl}
 z_1^{k-i}(z_1-1)^{\ell-j}
             (z_1+1)^{j-\ell-1}dz_1,
\end{aligned}
\end{equation}
recovering the formula of \cite{BdT24} up to gauge.

\appendix

\section{Determinants}

We provide a brief background on determinants following~\cite{KnudsenMumford}. All vector spaces in this appendix are assumed to be finite dimensional and all complexes are assumed to be bounded.

\subsection{Graded lines}

A \emph{graded line} is a pair $(L,\alpha)$ where $L\cong \CC$ is a one-dimensional vector space and $\alpha \in \ZZ$.

The \emph{tensor product} of graded lines $(L,\alpha)$ and $(M,\beta)$ is defined as 
\[
(L,\alpha) \otimes (M,\beta) :=(L\otimes M, \alpha+\beta),
\]
and the \emph{dual} is defined as 
\[
(L,\alpha)^{-1}:=(L^*,-\alpha),
\]
where $L^*$ denotes the dual of $L$. For any two graded lines $(L,\alpha)$ and $(M,\beta)$, we have the \emph{symmetry isomorphism}
\begin{equation}\label{eq:det_symmetry}
(L,\alpha) \otimes (M,\beta) \to (M,\beta) \otimes (L,\alpha),
\qquad
l \otimes m \mapsto (-1)^{\alpha\beta} m \otimes l.     
\end{equation}
For a graded line $(L,\alpha)$, we have the \emph{evaluation isomorphism}
\[
(L,\alpha)\otimes(L,\alpha)^{-1}\xrightarrow{\cong}(\CC,0),
\qquad
l\otimes\phi\mapsto\phi(l).
\]
We use these two isomorphisms whenever we swap tensor factors or move tensor factors between two sides of an isomorphism.

\subsection{Determinants of vector spaces}

For a vector space $V$, its \emph{determinant} is defined as the graded line
\[
\det V := \left(\bigwedge^{\dim V} V, \dim V \right).
\]

\begin{lemma}\label{lem:SES_det_isom}
For every short exact sequence of vector spaces
\[
0 \to U \xrightarrow{j} V \xrightarrow{p} W \to 0,
\]
there is a canonical isomorphism
\begin{equation} 
\det U \otimes \det W  \xrightarrow[]{\cong}  \det V
\end{equation}
\end{lemma}
\begin{proof}
Let $u_1,\dots,u_r$ and $w_1,\dots,w_s$ be bases for $U$ and $W$ respectively. Let $\hat w_i$ be any lift of $w_i$, \emph{i.e.} any element such that $p(\hat w_i)=w_i$. Then the map is given by
\[
u_1 \wedge \cdots \wedge u_r \otimes w_1 \wedge \cdots \wedge w_s
\mapsto
j(u_1) \wedge \cdots \wedge j(u_r)
\wedge
\hat w_1 \wedge \cdots \wedge \hat w_s.
\]
\end{proof}

\subsection{Determinants of complexes}

We now extend the definition to complexes of vector spaces. For a complex \[X^\bullet=[ \cdots \to X^{i-1} \xrightarrow{d^{i-1}} X^i \xrightarrow{d^i} X^{i+1} \to \cdots],
\]
we define
\[
\det X^\bullet := \bigotimes_{i \in \ZZ} (\det X^i)^{(-1)^i},
\]
where the tensor products are taken in increasing order.

\begin{lemma}\label{lem:det_addition}
For every short exact sequence of complexes
\[
0\to U^\bullet\to V^\bullet\to W^\bullet\to0,
\]
there is a canonical isomorphism
\begin{equation}\label{eq:det_addition}
\det U^\bullet\otimes\det W^\bullet
\xrightarrow{\cong}\det V^\bullet.
\end{equation}
\end{lemma}

\begin{proof}
For each $i$, applying \cref{lem:SES_det_isom} to the short exact sequence
\[
0\to U^i\to V^i\to W^i\to0
\]
gives a canonical isomorphism
\[
\det U^i\otimes\det W^i\xrightarrow{\cong}\det V^i.
\]
Taking alternating tensor products gives the required isomorphism.
\end{proof}

For a complex $X^\bullet$, we regard $H^\bullet(X^\bullet)$ as a complex with $0$ maps as differentials.

\begin{lemma}\label{lem:det-cohomology}
For every complex $X^\bullet$,
there is a canonical isomorphism
\begin{equation}\label{eq:det-cohomology}
\eta_{X^\bullet}:
\det X^\bullet\xrightarrow{\cong}
\det H^\bullet(X^\bullet).
\end{equation}
\end{lemma}

\begin{proof}
Let
\[
B^i:=\operatorname{im}d^{i-1},
\qquad
Z^i:=\ker d^i,
\]
so that we have short exact sequences 
\[
0 \to Z^i \to X^i \to B^{i+1} \to 0, \qquad 0 \to B^i \to Z^i \to H^i(X^\bullet) \to 0.
\]
Applying~\eqref{lem:SES_det_isom}, we obtain canonical isomorphisms
\[
\det X^i \cong \det Z^i \otimes \det B^{i+1},\qquad \det H^i(X^\bullet) \cong (\det B^i)^{-1} \otimes \det Z^i .
\]
Taking alternating tensor products gives the isomorphism $\eta_{X^\bullet}$.
\end{proof}

\begin{corollary}\label{cor:complexes_det_isom}
If $X^\bullet$ is acyclic (\emph{i.e.} $H^\bullet(X^\bullet)=0$), then we have a canonical isomorphism
\[
\det X^\bullet \xrightarrow[\cong]{\eta_{X^\bullet}} \det H^\bullet(X^\bullet) =\det 0 = (\CC,0).
\]
\end{corollary}

Generalizing \cref{lem:SES_det_isom}, we have:
\begin{corollary} \label{cor:LES_isom}
For every exact sequence of vector spaces
\[
0 \to V_0 \to V_1 \to \cdots \to V_n \to 0,
\]
there is a canonical isomorphism
\[
\bigotimes_{i \in 2\ZZ} \det V_i \xrightarrow{\cong} \bigotimes_{i \in 2 \ZZ+1} \det V_i.
\]
\end{corollary}

\begin{definition}
Let $X^\bullet$ be an acyclic complex. We call 
\[
\delta(X^\bullet):=\eta_{X^\bullet}^{-1}(1)
\]
the \emph{canonical element} of $X^\bullet$.
\end{definition}

The following lemma will be used repeatedly.

\begin{lemma}\label{lem:qis-det-coh}
Let
\[
0 \to U^\bullet \xrightarrow{j^\bullet} V^\bullet \xrightarrow{p^\bullet} W^\bullet \to 0
\]
be a short exact sequence of complexes such that $U^\bullet$ is acyclic, equivalently, $p^\bullet$ is a quasi-isomorphism. Then the canonical isomorphism
\[
(\CC,0) = \det H^\bullet(U^\bullet) \xrightarrow{\cong} \det H^\bullet(V^\bullet) \otimes \det H^\bullet(W^\bullet)^{-1}
\]
obtained by applying~\cref{cor:complexes_det_isom} to the long exact sequence in cohomology sends 
\[
1 \mapsto \bigotimes_i (\det H^i(p^\bullet))^{(-1)^{i+1}},
\]
under the isomorphism
\[
\det H^\bullet(V^\bullet) \otimes \det H^\bullet(W^\bullet)^{-1}
\cong
\bigotimes_i (\det H^i(V^\bullet) \otimes \det H^i(W^\bullet)^{-1})^{(-1)^i}.
\]

Similarly, if $W^\bullet$ is acyclic, then the canonical isomorphism
\[
(\CC,0) = \det H^\bullet(W^\bullet)^{-1}
\xrightarrow{\cong}
\det H^\bullet(U^\bullet) \otimes \det H^\bullet(V^\bullet)^{-1}
\]
sends
\[
1 \mapsto \bigotimes_i (\det H^i(j^\bullet))^{(-1)^{i+1}}.
\]
\end{lemma}

\begin{proof}
We prove the first statement; the second one is similar. Since $U^\bullet$ is acyclic, the long exact sequence in cohomology decomposes into short exact sequences
\[
\begin{gathered}
0 \to H^i(U^\bullet) \to H^i(V^\bullet) \xrightarrow{H^i(p^\bullet)} H^i(W^\bullet) \to 0, \\
0 \to H^i(W^\bullet) \xrightarrow{\text{id}} H^i(W^\bullet) \to H^{i+1}(U^\bullet) \to 0.
\end{gathered}
\]
The induced isomorphisms are 
\[
\det H^i(V^\bullet) \to \det H^i(U^\bullet) \otimes \det H^i(W^\bullet), \qquad \cdot \mapsto 1 \otimes \det H^i(p^\bullet)(\cdot) ,
\]
and
\[
\det H^i(W^\bullet) \to \det H^i(W^\bullet) \otimes \det H^{i+1}(U^\bullet),\qquad \cdot \mapsto \cdot \otimes 1.
\]
Taking alternating tensor products gives the result.
\end{proof}

\begin{proposition}[{\cite[Theorem~3.3]{BreuningBurns}}]\label{prop:compatiblity_det_chom}
For every short exact sequence of complexes
\[
0\to U^\bullet\to V^\bullet\to W^\bullet\to0,
\]
the following diagram commutes:
\[
\begin{tikzcd}
\det U^\bullet\otimes\det W^\bullet
\arrow[r,"\cong"]
\arrow[d,"\eta_{U^\bullet}\otimes\eta_{W^\bullet}"']
&
\det V^\bullet
\arrow[d,"\eta_{V^\bullet}"]
\\
\det H^\bullet(U^\bullet)
\otimes\det H^\bullet(W^\bullet)
\arrow[r,"\cong"']
&
\det H^\bullet(V^\bullet),
\end{tikzcd}
\]
where the bottom isomorphism is obtained by applying~\eqref{cor:LES_isom} to the long exact sequence in cohomology.
\end{proposition}

\end{document}